\documentclass[11pt,reqno]{amsart}
\usepackage[a4paper,margin=25mm]{geometry}
\usepackage[T1]{fontenc}
\usepackage{lmodern,amssymb}
\usepackage[expansion=false]{microtype}
\usepackage[hidelinks]{hyperref}
\newcommand{\R}{\mathbb R}
\newcommand{\Spar}{\mathcal S}
\newcommand{\D}{\mathcal D}
\newcommand{\C}{\mathcal C}
\newcommand{\A}{\mathcal A}
\newcommand{\V}{\mathcal V}
\newcommand{\N}[1]{\left\|#1\right\|_{L^2(\sigma)}}
\newcommand{\bg}{\mathbf g}
\newcommand{\normg}{|\mathbf g|}
\newcommand{\QF}{\mathcal H_Q}
\newcommand{\K}{\mathcal K}
\newcommand{\F}{\mathcal F}
\newcommand{\ind}{\mathbf 1}
\newcommand{\av}[2]{\langle #1\rangle_{#2}}
\newcommand{\avp}[3]{\langle #1\rangle_{#2,#3}}
\newcommand{\Lip}{\operatorname{Lip}}
\newcommand{\dist}{\operatorname{dist}}
\newtheorem{theorem}{Theorem}
\newtheorem{proposition}[theorem]{Proposition}
\title[Weighted estimates for rough singular integrals]{The sharp power of the $A_2$ characteristic\\ for rough homogeneous singular integrals}

\author[P. Honz\'ik]{Petr Honz\'ik}
\address[P. Honz\'ik]{Department of Mathematics, Charles University, 116 36 Praha 1, Czech Republic}
\email{honzik@gmail.com}

\author[A.K. Lerner]{Andrei K. Lerner}
\address[A.K. Lerner]{Department of Mathematics,
Bar-Ilan University, 5290002 Ramat Gan, Israel}
\email{lernera@math.biu.ac.il}

\thanks{The first author was supported by the grant GAČR P201/24-10505S, the second author was supported by Israel Science Foundation grant no. 807/26.}

\subjclass[2020]{Primary 42B20, Secondary 42B25}
\keywords{Rough homogeneous singular integrals, sharp weighted norm inequalities,
$A_2$ weights, maximal truncations, Dini continuity, sparse domination}
\date{}
\hypersetup{pdftitle={The sharp power of the A2 characteristic for rough homogeneous singular integrals},pdfauthor={}}
\begin{document}
\begin{abstract}
We prove the sharp estimate
$\|T_\Omega\|_{L^2(w)\to L^2(w)}\le C_d\|\Omega\|_\infty[w]_{A_2}^{3/2}$
for rough homogeneous singular integrals. This settles the question
of the optimal power in view of a lower bound of Honz\'ik. The key
step is a linear $A_2$ estimate for Dini continuous angular functions
in which the Dini integral enters to the power $1/2$. This power
is also sharp. We obtain the same estimates for the maximal
truncation. We also show that the factor $p'$ in the usual $(1,p)$
sparse bound is optimal as $p$ tends to one, even for a fixed angular
function.
\end{abstract}
\maketitle

\section*{Introduction}

Hyt\"onen's $A_2$ theorem~\cite{Hyt} is a fundamental result in
weighted harmonic analysis. In the form due to Lacey~\cite{Lacey}
and refined by Hyt\"onen, Roncal and Tapiola~\cite{HRT}, it states
that every Calder\'on--Zygmund operator $T$ with a Dini continuous
kernel of modulus $\omega$ satisfies
\begin{equation}\label{generalDini}
 \|T\|_{L^2(w)\to L^2(w)}
 \le C_T\|\omega\|_{\mathrm{Dini}}[w]_{A_2}
 \qquad (w\in A_2).
\end{equation}
Here $\|\omega\|_{\mathrm{Dini}}=\int_0^1\omega(u)\,du/u$.
We normalize the kernel modulus by $\omega(1)=1$ and specify the
dependence of $C_T$ on $T$ in Section~\ref{rough}. The linear
dependence on $[w]_{A_2}$ is sharp already for the Hilbert transform.

For a weight $v$ on $\R^d$ we write $v(Q)=\int_Q v(x)\,dx$ and
$v_Q=v(Q)/|Q|$. With $\sigma=w^{-1}$, we have
$[w]_{A_2}=\sup_Q w_Q\sigma_Q$, where the supremum is taken over
cubes in $\R^d$ with sides parallel to the coordinate axes.
The weights for which this supremum is finite form the class $A_2$.

In his proof of Hyt\"onen's theorem, Lerner \cite{IMRN,NYJM} reduced
the problem to estimating positive dyadic averaging operators
associated with sparse families of cubes. Recall that a family
$\Spar$ is $\eta$-sparse, $0<\eta<1$, if there exist pairwise
disjoint measurable sets $E_Q\subseteq Q$, $Q\in\Spar$, such that
$|E_Q|\ge\eta|Q|$. We use the notation
\[
 \avp{h}{Q}{p}=\left(\frac1{|Q|}\int_Q |h|^p\right)^{1/p},
 \qquad \av{h}{Q}=\avp{h}{Q}{1}.
\]
The basic estimate behind this approach is
\[
 \sum_{Q\in\Spar}|Q|\av{f}{Q}\av{g}{Q}
 \lesssim_d [w]_{A_2}\|f\|_{L^2(w)}\|g\|_{L^2(\sigma)} .
\]
Throughout the paper the sparseness parameter is fixed and sufficiently
small, depending only on the dimension.

Consider now the rough homogeneous singular integral
\[
 T_\Omega f(x)=\operatorname{p.v.}\int_{\R^d}
       f(x-y)\frac{\Omega(y/|y|)}{|y|^d}\,dy ,
\]
where $d\ge2$, $\Omega\in L^\infty(\mathbb S^{d-1})$ and
$\int_{\mathbb S^{d-1}}\Omega\,d\theta=0$. No smoothness is assumed
on $\Omega$. Hyt\"onen, Roncal and Tapiola \cite{HRT} proved that
\[
 \|T_\Omega\|_{L^2(w)\to L^2(w)}
       \lesssim_d\|\Omega\|_\infty [w]_{A_2}^2 .
\]
They conjectured that the power two could be replaced by one.

Conde-Alonso, Culiuc, Di Plinio and Ou \cite[Theorem~A]{CCDO} gave
a proof of the quadratic bound by sparse domination. They showed that
for every $p>1$ and every pair of bounded, compactly supported
functions $f,g$,
\begin{equation}\label{known}
 |\langle T_\Omega f,g\rangle|
 \lesssim_d p'\|\Omega\|_\infty
 \sup_{\Spar}\sum_{Q\in\Spar}|Q|\av{f}{Q}\avp{g}{Q}{p},
 \qquad p'=\frac{p}{p-1}.
\end{equation}
Here $\langle u,v\rangle=\int_{\R^d}uv$ and the supremum is over
sparse families. A different proof of \eqref{known} was given by
Lerner \cite{Revista}. Applying \eqref{known} to the transpose
allows us to put the $L^p$ average on $f$ instead of $g$.

It is worth recalling how the two factors of $[w]_{A_2}$ arise in
this proof. Take $p=1+c_d/[w]_{A_2}$ with $c_d$ sufficiently small.
By the reverse H\"older inequality, the sparse sum in \eqref{known}
is then bounded by
$C_d[w]_{A_2}\|f\|_{L^2(w)}\|g\|_{L^2(\sigma)}$.
We recall the argument at the end of Section~\ref{sharpness}.
The second factor comes from $p'=1+[w]_{A_2}/c_d$.

Honz\'ik \cite{H} disproved the conjectured linear bound. He
constructed examples in the plane showing that the power of $[w]_{A_2}$
must be at least $3/2$. As he observed, this also rules out a uniform
sparse bound with two $L^1$ averages.

In view of Honz\'ik's example it is natural to ask whether we can
replace $p'$ in \eqref{known} by $\sqrt{p'}$. The preceding argument
would then give the exponent $3/2$. In Section~\ref{sharpness} we
show that even a factor $o(p')$ is impossible as $p\downarrow1$,
for a single fixed $\Omega$. In fact, we give an example for which
the best bound obtainable by applying \eqref{known} to $f$ and $g$
is quadratic in $[w]_{A_2}$. This remains true if we allow $L^p$
and $L^q$ averages on the two functions and choose $1\le p,q\le3/2$
after seeing the weight and the functions.

One might therefore expect that the quadratic weighted bound is
sharp and that Honz\'ik's lower bound can be improved. Surprisingly,
his exponent is exact.

The key to the proof is an estimate for smooth angular functions.
Indeed, we shall approximate an arbitrary bounded $\Omega$ by smooth
functions and apply a weighted estimate to the differences of
successive approximations. The final power of $[w]_{A_2}$ will depend
on how the constant in this estimate grows as the approximations
become finer.

To explain this point, suppose that $\Omega$ is continuous and
denote its modulus of continuity by
\[
 \omega_\Omega(u)=
 \sup_{\substack{\theta,\varphi\in\mathbb S^{d-1}\\|\theta-\varphi|\le u}}
             |\Omega(\theta)-\Omega(\varphi)|.
\]
If $\Omega$ is Dini continuous, \eqref{generalDini} gives
\[
 \|T_\Omega\|_{L^2(w)\to L^2(w)}
 \lesssim_d \|\omega_\Omega\|_{\mathrm{Dini}}[w]_{A_2},
\]
as we explain in Section~\ref{rough}. For $\|\Omega\|_\infty=1$
we can replace the Dini integral by its square root. This improvement
is precisely what allows us to obtain the power $3/2$ for an
arbitrary bounded~$\Omega$. We state the two estimates in the order
in which we prove them.

\begin{theorem}\label{main}
Let $d\ge2$, let $\Omega\in L^\infty(\mathbb S^{d-1})$ have mean
zero and let $w\in A_2$. The operator $T_\Omega$, initially defined
on $C_c^\infty(\R^d)$, extends to $L^2(w)$ and satisfies the following
estimates.

\smallskip
\noindent\textup{(i)} If $\Omega$ is Dini continuous, then
\begin{equation}\label{dinibound}
 \|T_\Omega\|_{L^2(w)\to L^2(w)}
 \lesssim_d
 \big(\|\Omega\|_\infty\|\omega_\Omega\|_{\mathrm{Dini}}\big)^{1/2}
 [w]_{A_2}.
\end{equation}
For $\|\Omega\|_\infty=1$ the power $1/2$ of the Dini integral
is optimal in every dimension, even for infinitely differentiable
angular functions.

\smallskip
\noindent\textup{(ii)} Without any smoothness assumption on $\Omega$, we have
\[
 \|T_\Omega\|_{L^2(w)\to L^2(w)}
 \lesssim_d \|\Omega\|_\infty [w]_{A_2}^{3/2}.
\]
In every dimension the power $3/2$ is optimal even for a fixed
real, even function $\Omega$.
\end{theorem}

In deducing part~\textup{(ii)} from part~\textup{(i)} we need only
the case of Lipschitz angular functions. In Section~\ref{rough} we
also give a stronger form of part~\textup{(i)} which applies to
certain angular functions for which the Dini integral is infinite.

We next consider the maximal truncation
\[
 T_\Omega^* f(x)=\sup_{\varepsilon>0}
 \left|\int_{|y|>\varepsilon} f(x-y)
             \frac{\Omega(y/|y|)}{|y|^d}\,dy\right|.
\]
Di Plinio, Hyt\"onen and Li \cite{DPHL} obtained the quadratic $A_2$
bound for this operator. More recently Wu \cite[Theorem~1.1]{Wu}
obtained \eqref{known} with $T_\Omega^*$ in place of $T_\Omega$.
Both estimates in Theorem~\ref{main} extend to the maximal truncation.

\begin{theorem}\label{maximal}
Let $d\ge2$, let $\Omega\in L^\infty(\mathbb S^{d-1})$ have mean
zero and let $w\in A_2$.

\smallskip
\noindent\textup{(i)} If $\Omega$ is Dini continuous, then
\[
 \|T_\Omega^*\|_{L^2(w)\to L^2(w)}
 \lesssim_d
 \big(\|\Omega\|_\infty\|\omega_\Omega\|_{\mathrm{Dini}}\big)^{1/2}
 [w]_{A_2}.
\]

\noindent\textup{(ii)} Without any smoothness assumption on $\Omega$, we have
\[
 \|T_\Omega^*\|_{L^2(w)\to L^2(w)}
 \lesssim_d\|\Omega\|_\infty [w]_{A_2}^{3/2}.
\]
Both estimates are sharp in the sense of Theorem~\ref{main}.
\end{theorem}

For $f\in C_c^\infty(\R^d)$ we have $|T_\Omega f|\le T_\Omega^*f$.
Thus the upper bounds in Theorem~\ref{main} also follow from
Theorem~\ref{maximal} by density. We give the simpler proof of
Theorem~\ref{main} first. For the principal value we can use
the weak type estimates behind the proof of \eqref{known}.
For the maximal truncation we will need an additional $L^2$
estimate for partial sums.

\subsection*{The idea of the proof}
Suppose $\|\Omega\|_\infty\le1$ and $\Lip(\Omega)\le2^k$, where
$k\ge1$ is an integer and the Lipschitz constant is taken with
respect to Euclidean distance on the sphere. As always, $\Omega$
has mean zero. Since $\omega_\Omega(u)\le\min(2,2^k u)$, the Dini
integral is at most $Ck$. Thus \eqref{generalDini} gives a bound of
order $k[w]_{A_2}$. The main step is to prove
\begin{equation}\label{smoothbound}
 \|T_\Omega\|_{L^2(w)\to L^2(w)}
 \lesssim_d \sqrt{k}\,[w]_{A_2}.
\end{equation}

\medskip
\noindent\emph{Why does the square root give the power $3/2$?}
Following Hyt\"onen, Roncal and Tapiola \cite{HRT}, we write the rough
operator as a sum of smooth operators. We smooth $\Omega$ directly on
the sphere, so that each summand is a homogeneous singular integral.
Let $\Omega_k$ be a smooth average of $\Omega$ over directions within
distance $2^{-k}$. In the unweighted $L^2$ operator norm we have
\[
 T_\Omega=T_{\Omega_1}+
   \sum_{k=1,2,4,\ldots}(T_{\Omega_{2k}}-T_{\Omega_k}).
\]
For continuous $\Omega$ the angular part of the difference indexed by $k$
has supremum norm at most $2\omega_\Omega(2^{-k})$ and Lipschitz
constant at most $C_d2^{2k}\omega_\Omega(2^{-k})$. After normalization,
\eqref{smoothbound} gives a bound of order
$[w]_{A_2}\sqrt{k}\,\omega_\Omega(2^{-k})$ for its weighted norm.
Summing gives a slightly stronger estimate than \eqref{dinibound}.

For arbitrary $\Omega$ of norm at most one, the same difference
has unweighted $L^2$ norm $O_d(2^{-k/2})$ and its angular part has
Dini integral $O_d(k)$. Interpolating the unweighted estimate with
\eqref{dinibound} for a slightly higher power of $w$ gives
\[
 \|T_{\Omega_{2k}}-T_{\Omega_k}\|_{L^2(w)\to L^2(w)}
 \lesssim_d [w]_{A_2}\sqrt{k}\,2^{-c_d k/[w]_{A_2}}.
\]
The sum over powers of two is $O_d([w]_{A_2}^{3/2})$. Using
\eqref{generalDini} in this argument would replace $\sqrt{k}$ by
$k$ and give the quadratic bound.

\medskip
\noindent\emph{A representation of $\langle Tf,g\rangle$ as a sparse sum of localized terms.}
Write $T=T_\Omega$ and take $k$ to be a power of two. Starting with
a dyadic cube containing both supports, we construct a sparse family
$\Spar$ recursively. For each $Q\in\Spar$ we select stopping children
$\C(Q)$ covering the points in $Q$ where $M(f\ind_Q)$, $M(g\ind_Q)$
or $M(f\ind_{3Q})$ exceeds a fixed large multiple of $\av{f}{Q}$,
$\av{g}{Q}$ or $\av{f}{3Q}$, respectively. Here $M$ is the
Hardy--Littlewood maximal operator. We put
\[
 D_Q(f,g)=\langle T(f\ind_{3Q}),g\ind_Q\rangle-
 \sum_{R\in\C(Q)}\langle T(f\ind_{3R}),g\ind_R\rangle .
\]
Each subtracted pairing is passed to the corresponding child. Thus
$\langle Tf,g\rangle=\sum_{Q\in\Spar}D_Q(f,g)$. We can restrict
both inputs of $D_Q$ to $Q$ at the cost of a boundary term with
the usual linear weighted estimate.

\medskip
\noindent\emph{An estimate for $D_Q(f\chi_Q,g\chi_Q)$.}
Fix $Q\in\Spar$. We decompose this pairing and obtain two
different estimates for each of its main terms. One counts
stopping steps and the other counts ordinary dyadic subdivisions.
A single stopping step may require many such subdivisions.

If we could bound the absolute value
of the pairing on every $Q$ by $C\sqrt{k}\,|Q|\av{f}{Q}\av{g}{Q}$,
summation would give precisely the sparse bound ruled out in
Section~\ref{sharpness}. We must therefore keep track of how the
stopping cubes are situated relative to one another.

More precisely, in Sections~\ref{stopping} and~\ref{pieces} we decompose $g\ind_Q$
according to the number of stopping steps. With $d\mu=|g|\,dx$ we obtain
\[
 |D_Q(f\ind_Q,g\ind_Q)|\lesssim
 \av{f}{Q}\left(\mu(Q)+\sum_{l=1,2,4,\ldots,k} c_{Q,l}\right).
\]
The term $\av{f}{Q}\mu(Q)$ already has the desired form.
The terms $c_{Q,l}$ measure the contributions from changes in
the averages of $g$ between stopping steps $l$ and $2l$.

Starting from $Q$, take $l$ successive stopping children.
Denote the first cube reached by $R$ and the last by $W$.
By cancellation we need only retain those $W$ for which the
$l-1$ steps from $R$ to $W$ span at most $2k$ dyadic generations.
Let $E_{Q,l}$ be their union. For $x\in R$ let $n_Q(x)$ count
the dyadic subdivisions from $Q$ to $R$, up to $k$.
For each $c_{Q,l}$ we prove
\[
 c_{Q,l}\lesssim l\,\mu(Q)^{1/4}\mu(E_{Q,l})^{3/4},
 \qquad c_{Q,l}\lesssim\int_{E_{Q,l}}n_Q\,d\mu .
\]
For $l=1$ we have $W=R$. If most of the mass of $|g|$ on $Q$ lies
in children at least $k$ dyadic generations below $Q$, the second
bound costs a factor $k$, while the first gives $C\mu(Q)$.
Conversely, suppose $l$ is large and $\mu(E_{Q,l})$ is comparable
to $\mu(Q)$. The first bound then costs a factor $l$, while the
second gives $C\,i\,\mu(Q)$ if the first step spans at most $i$ dyadic
generations.

\medskip
\noindent\emph{Summing the estimates for $c_{Q,l}$ over $l$ and $Q$.}
Suppose every stopping step spans exactly $i$ dyadic generations.
Then $(l-1)i\le2k$ on the retained cubes. Thus many stopping
steps force each step to be short. For $l\le\sqrt{k}$ the first
bound gives $c_{Q,l}\lesssim l\mu(Q)$. For $l>\sqrt{k}$ the second
gives $c_{Q,l}\lesssim i\,\mu(Q)\le2k\mu(Q)/(l-1)$.
Since $l$ runs through powers of two, both sums are geometric
and together give $C\sqrt{k}\,\mu(Q)$.

In general the first step can be arbitrarily long even if the next
$l-1$ steps are short. The compensation appears when we sum over
the starting cubes $Q$. Take $c_{Q,l}=0$ if $\av{f}{Q}=0$.
Along a chain the intervals of generations traversed by first steps
are disjoint. Counting them together gives, for each dyadic cube $P$,
\[
 \sum_{\substack{Q\in\Spar\\Q\subseteq P}}\sum_l l c_{Q,l}
 \lesssim k\sum_{\substack{U\in\Spar\\U\subseteq P}}\mu(U).
\]
To use this estimate we need to control the square of a weighted
$L^2$ norm. We group the cubes so that the sum for one group is
constant on the starting cube of every group below it. Subtracting
one weighted average from each group makes the resulting functions
pairwise orthogonal. This is how a single factor of $k$ in the
count gives $\sqrt{k}$ in the norm.

On each $Q$ the weights determine whether to decompose $g$ or $f$.
In the second case we pass to the transpose by the kernel size
bound. For maximal truncations we restrict both variables to the
same set on each annulus and prove the first local bound by an
$L^2$ estimate for maximal partial sums. The weighted argument is unchanged.

The paper is organized as follows. Section~\ref{rough} reduces
Theorem~\ref{main} to \eqref{smoothbound}. Sections~\ref{stopping}
and~\ref{pieces} prove the local estimates. Sections~\ref{counting}
and~\ref{summation} give the counting argument and the weighted
summation. Section~\ref{maxproof} proves Theorem~\ref{maximal}.
Section~\ref{sharpness} treats sharpness and the limits of sparse domination.

\vskip 2mm
After this paper was posted on arXiv, the authors learned that Kangwei Li had independently obtained the second part of Theorem 1 using a different approach.

\section{Reduction to the estimate for Lipschitz angular functions}\label{rough}
Throughout this section we assume \eqref{smoothbound}, whose proof
occupies Sections~\ref{stopping}--\ref{summation}. We first use
this estimate to prove Theorem~\ref{main}\textup{(i)}. We then
show how part~\textup{(i)}, together with an unweighted $L^2$
estimate for the error of approximation, implies part~\textup{(ii)}.
We prove sharpness in Section~\ref{sharpness}.

\subsection*{The dependence on the Dini integral}
We first give the details of the comparison between
\eqref{generalDini} and \eqref{dinibound}. Hyt\"onen \cite{Hyt}
proved the $A_2$ theorem for H\"older continuous kernels.
Lacey \cite{Lacey} showed that Dini continuity suffices.
Hyt\"onen, Roncal and Tapiola \cite[Theorem~1.3]{HRT} made the
dependence on the Dini integral explicit.

Let $K$ be the kernel of $T$ and suppose that $|K(x,y)|\le C_K|x-y|^{-d}$ and
\[
 |K(x,y)-K(x',y)|+|K(y,x)-K(y,x')|
 \le \frac{C_K}{|x-y|^d}\,
       \omega\left(\frac{|x-x'|}{|x-y|}\right)
 \quad\text{if } |x-x'|\le |x-y|/2.
\]
Here $\omega$ is nondecreasing and subadditive, with $\omega(0)=0$
and $\omega(1)=1$. The quantitative bound is
\[
 \|T\|_{L^2(w)\to L^2(w)}
 \lesssim_d \big(\|T\|_{L^2\to L^2}+C_K+
                    C_K\|\omega\|_{\mathrm{Dini}}\big)[w]_{A_2}.
\]
In \cite{HRT} this estimate is proved for the maximal truncation,
so it applies immediately to principal value operators. For general
$T$ it also follows from \cite[Theorem~3.1]{NYJM} and the weighted
estimate for sparse sums recalled in the introduction.
Since $1=\omega(1)\le2\omega(1/2)$, integration over $[1/2,1]$
gives $\|\omega\|_{\mathrm{Dini}}\ge(\log2)/2$. This proves
\eqref{generalDini} with $C_T=C_d(\|T\|_{L^2\to L^2}+C_K)$.

For $T_\Omega$ we can take $C_T=C_d\|\Omega\|_\infty$.
Indeed, the unweighted $L^2$ bound is recalled below. To check
the kernel estimates, let $\widetilde\omega_\Omega$ be the modulus
of $\Omega$ measured in angular distance on the sphere. This modulus
is subadditive, as we see by subdividing a shortest arc. Put
\[
 \rho(u)=u\|\Omega\|_\infty+\widetilde\omega_\Omega(2u).
\]
A displacement of size $u|x|$, with $u\le1/2$, changes the direction
of $x$ by an angle of at most $\arcsin u\le2u$ and changes
$|x|^{-d}$ by at most $C_du|x|^{-d}$. Thus the kernel estimates
hold with $\omega=\rho/\rho(1)$ and $C_K=C_d\|\Omega\|_\infty$,
since $\|\Omega\|_\infty\le\rho(1)\le3\|\Omega\|_\infty$.
We may of course assume that $\Omega\ne0$.

Since $\widetilde\omega_\Omega(v)\le\omega_\Omega(v)$ and
$\widetilde\omega_\Omega(v)\le2\|\Omega\|_\infty$, we obtain
\[
 \|\Omega\|_\infty\|\omega\|_{\mathrm{Dini}}
 \le\|\rho\|_{\mathrm{Dini}}
 \lesssim \|\Omega\|_\infty+\|\omega_\Omega\|_{\mathrm{Dini}}.
\]
Finally, any two points of the sphere can be joined by an arc of
length at most $\pi$. Dividing the arc into seven equal parts
shows that the oscillation of $\Omega$ is at most
$7\omega_\Omega(1/2)$. As $\Omega$ has mean zero, it follows that
\[
 \|\Omega\|_\infty\le 7\omega_\Omega(1/2)
 \lesssim\|\omega_\Omega\|_{\mathrm{Dini}}.
\]
This gives the estimate for $T_\Omega$ stated just before
Theorem~\ref{main}.

\subsection*{Angular approximation}
Let $\eta$ be a smooth nonnegative function on $[0,\infty)$, equal to
one near zero and vanishing on $[1,\infty)$. For $k\ge1$ put
\[
 p_k(\theta,\varphi)=c_k\eta(2^{2k}|\theta-\varphi|^2),\qquad
 \Omega_k(\theta)=\int_{\mathbb S^{d-1}}p_k(\theta,\varphi)
                                  \Omega(\varphi)\,d\varphi,
\]
where $c_k$ is chosen so that the integral of $p_k$ in $\varphi$ is
one. Rotation invariance makes $c_k$ independent of $\theta$ and
symmetry shows that $\Omega_k$ has mean zero. We have
\[
 \|\Omega_k\|_\infty\le\|\Omega\|_\infty,\qquad
 \Lip(\Omega_k)\lesssim_d 2^k\|\Omega\|_\infty .
\]
Indeed, $c_k\simeq_d 2^{(d-1)k}$ and differentiation of the cutoff
costs at most $C2^k$ on a cap of measure $O_d(2^{-(d-1)k})$.
The integral of $|\nabla_\theta p_k|$ is therefore at most $C_d2^k$.
Here the gradient is tangential to the sphere, and the length of
a shortest arc is comparable to the Euclidean distance between
its endpoints.

\subsection*{A stronger form of Theorem~\ref{main}\textup{(i)}}
For a continuous angular function of mean zero we prove
\begin{equation}\label{modulus}
 \|T_\Omega\|_{L^2(w)\to L^2(w)}
 \lesssim_d [w]_{A_2}\int_0^1
    \frac{\omega_\Omega(u)}{\sqrt{\log(e/u)}}\,\frac{du}{u}
\end{equation}
whenever the integral on the right is finite. We write
$\omega=\omega_\Omega$ in this proof. The support of the averaging
kernel gives $\|\Omega-\Omega_k\|_\infty\le\omega(2^{-k})$.
Moreover,
\[
 \nabla\Omega_k(\theta)=\int_{\mathbb S^{d-1}}\nabla_\theta
 p_k(\theta,\varphi)\big(\Omega(\varphi)-\Omega(\theta)\big)\,d\varphi,
\]
since $\nabla_\theta p_k$ has integral zero. Consequently
$\Lip(\Omega_k)\lesssim_d2^k\omega(2^{-k})$.

For $k=1,2,4,\ldots$, set $\Phi_k=\Omega_{2k}-\Omega_k$. Then
\[
 \|\Phi_k\|_\infty\le2\omega(2^{-k}),\qquad
 \Lip(\Phi_k)\lesssim_d 2^{2k}\omega(2^{-k}).
\]
Applying \eqref{smoothbound} with index $2k$ to
$\Phi_k/(C_d\omega(2^{-k}))$, omitting zero terms, gives
\[
 \|T_{\Phi_k}\|_{L^2(w)\to L^2(w)}
 \lesssim_d [w]_{A_2}\sqrt{k}\,\omega(2^{-k}).
\]
By monotonicity,
\[
 \sqrt{k}\,\omega(2^{-k})\lesssim
 \int_{2^{-k}}^{2^{-k/2}}\frac{\omega(u)}{\sqrt{\log(e/u)}}\,\frac{du}{u}.
\]
These intervals have disjoint interiors. Also, the norm of
$T_{\Omega_1}$ is at most $C_d[w]_{A_2}\|\Omega\|_\infty$ by
\eqref{smoothbound} applied to $\Omega_1/(C_d\|\Omega\|_\infty)$
when $\Omega\ne0$. As we saw at the beginning of this section,
$\|\Omega\|_\infty\le 7\omega(1/2)$. Integration over $[1/2,1]$
bounds $\omega(1/2)$ by a constant times the integral in
\eqref{modulus}.

We may now sum the bounds for $T_{\Omega_1}$ and $T_{\Phi_k}$.
The partial sums telescope to $T_{\Omega_{2k}}$. Since
$\Omega_{2k}\to\Omega$ uniformly, $T_{\Omega_{2k}}f\to T_\Omega f$
pointwise for $f\in C_c^\infty(\R^d)$. Indeed, on $|y|<1$ we can
subtract $f(x)$ from $f(x-y)$ by mean zero. Fatou's lemma followed
by density proves \eqref{modulus}.

To obtain \eqref{dinibound}, square the integral in \eqref{modulus}
and use symmetry. The square equals
\[
 2\int_0^1\frac{\omega(u)}{\sqrt{\log(e/u)}}
   \left(\int_u^1\frac{\omega(v)}{\sqrt{\log(e/v)}}\frac{dv}{v}\right)
        \frac{du}{u}.
\]
Since $\omega(v)\le2\|\Omega\|_\infty$, the inner integral is at most
$4\|\Omega\|_\infty(\sqrt{\log(e/u)}-1)$. Thus the square is at
most $8\|\Omega\|_\infty\|\omega\|_{\mathrm{Dini}}$. This proves the
upper bound in Theorem~\ref{main}\textup{(i)}.

For example, the integral in \eqref{modulus} can be finite when the
Dini integral diverges. Fix $\theta_0\in\mathbb S^{d-1}$ and let
$\phi(0)=0$, $\phi(u)=(\log(e/u))^{-3/4}$ for $0<u\le e^{-2}$,
extending $\phi$ by a constant for larger $u$. Subtract the spherical
average from $\phi(|\theta-\theta_0|)$ to obtain $\Omega(\theta)$.
Since $\phi$ is nondecreasing and concave, we have
$|\phi(a)-\phi(b)|\le\phi(|a-b|)$. Taking one point equal to $\theta_0$
shows that $\omega_\Omega(u)=\phi(u)$ for $0<u\le1$. The two
integrals now have the asserted behavior.

\subsection*{Deduction of Theorem~\ref{main}\textup{(ii)} from part~\textup{(i)}}
Assume only that $\|\Omega\|_\infty\le1$ and that $\Omega$ has mean
zero. We follow the approximation and interpolation argument of
Hyt\"onen, Roncal and Tapiola \cite{HRT}, using the angular averages
above.

We claim that
\begin{equation}\label{unweighted}
 \|T_\Omega-T_{\Omega_k}\|_{L^2\to L^2}\lesssim_d 2^{-k/2}.
\end{equation}
Choose a smooth partition of unity $\sum_{j\in\mathbb Z}\psi(2^j r)=1$ for $r>0$,
where $\psi$ is supported in $(1/2,2)$. In polar coordinates the multiplier
of the $j$-th annulus of the difference is
\[
 \int_{\mathbb S^{d-1}}(\Omega-\Omega_k)(\theta)
      \varphi(2^{-j}\theta\cdot\xi)\,d\theta,\qquad
 \varphi(s)=\int_0^\infty e^{-2\pi i rs}\psi(r)\,\frac{dr}{r}.
\]
For $\xi\ne0$ put $\tau=2^{-j}|\xi|$. Moving the averaging operator onto $\varphi$ bounds
this integral by $C_d2^{-k}\tau$, since $\varphi'$ is bounded. On the other hand,
$|\varphi(s)|\lesssim(1+|s|)^{-2}$ gives a bound $C_d/\tau$. Indeed, for $\tau>1$
the strip $|\theta\cdot\xi|\le |\xi|/\tau$ has surface measure
$O_d(1/\tau)$, and doubling its width costs at most a factor $C_d2^l$
after $l$ doublings, while the integrand decays as $2^{-2l}$ on the
successive differences. Splitting at $\tau=2^{k/2}$ gives
$\sum_j\min(2^{-k}\tau,\tau^{-1})\lesssim 2^{-k/2}$.
Plancherel now proves \eqref{unweighted}. The annular sums give
the principal value on smooth compactly supported functions by mean zero.
For $T_\Omega$ itself the same argument gives the uniform unweighted
$L^2$ bound used in the introduction. Indeed, mean zero permits
subtraction of $\varphi(0)$ in the angular integral, giving the
summable estimate $C_d\min(\tau,\tau^{-1})$ for each multiplier.

Let $k$ run through $1,2,4,\ldots$ and put
\[
 \Phi_k=\Omega_{2k}-\Omega_k,\qquad
 U_k=T_{\Phi_k}=T_{\Omega_{2k}}-T_{\Omega_k}.
\]
By \eqref{unweighted} and the triangle inequality,
$\|U_k\|_{L^2\to L^2}\lesssim_d 2^{-k/2}$. To obtain the weighted
estimate we use part~\textup{(i)}. Indeed, $\Phi_k$ has mean zero,
$\|\Phi_k\|_\infty\le2$ and $\Lip(\Phi_k)\le C_d2^{2k}$. Hence
\[
 \|\omega_{\Phi_k}\|_{\mathrm{Dini}}
 \le\int_0^1\min(4,C_d2^{2k}u)\,\frac{du}{u}\lesssim_d k .
\]
It follows from \eqref{dinibound} that for every $v\in A_2$,
\[
 \|U_k\|_{L^2(v)\to L^2(v)}\lesssim_d\sqrt{k}\,[v]_{A_2}.
\]

The quantitative reverse H\"older inequality \cite[Theorem~3.15]{HRT}
applies to both $w$ and $w^{-1}$ with exponent $1+\varepsilon$,
where $\varepsilon=c_d/[w]_{A_2}$, since both $A_\infty$ characteristics
are at most a dimensional constant times $[w]_{A_2}$. It gives
\[
 [w^{1+\varepsilon}]_{A_2}\le 4[w]_{A_2}^{1+\varepsilon}.
\]
We apply the preceding bound for $U_k$ with $v=w^{1+\varepsilon}$.
Interpolating with the unweighted estimate, with parameter
$\theta=1/(1+\varepsilon)$ so that $v^\theta=w$, we obtain
\begin{align*}
 \|U_k\|_{L^2(w)\to L^2(w)}
 &\lesssim_d (2^{-k/2})^{1-\theta}
  \big(\sqrt{k}\,[w]_{A_2}^{1+\varepsilon}\big)^\theta\\
 &\lesssim_d [w]_{A_2}\sqrt{k}\,2^{-c_d' k/[w]_{A_2}} .
\end{align*}

For $k\le [w]_{A_2}$ the sum of $\sqrt{k}$ over powers of two is
$O([w]_{A_2}^{1/2})$. For larger $k$ each interval
$(2^l[w]_{A_2},2^{l+1}[w]_{A_2}]$ contains at most one term and
$\sum_{l\ge0} 2^{l/2}2^{-c_d'2^l}<\infty$. The initial term
$T_{\Omega_1}$ has norm at most $C_d[w]_{A_2}$ by part~\textup{(i)}.
Adding these bounds gives
\[
 \|T_\Omega\|_{L^2(w)\to L^2(w)}\lesssim_d [w]_{A_2}^{3/2}.
\]
Indeed the partial sums converge in unweighted $L^2$ on bounded compactly
supported functions by \eqref{unweighted}, so one can use Fatou's lemma
along a subsequence and then density. Scaling by $\|\Omega\|_\infty$
gives the upper bound in Theorem~\ref{main}\textup{(ii)}.

\section{Stopping cubes and a local estimate for the pairing}\label{stopping}

We now prove \eqref{smoothbound}. Throughout
Sections~\ref{stopping}--\ref{summation}, $T=T_\Omega$ with kernel $K(z)=\Omega(z/|z|)/|z|^d$,
$\int_{\mathbb S^{d-1}}\Omega=0$, $\|\Omega\|_\infty\le1$ and
$\Lip(\Omega)\le2^k$. By increasing $k\ge1$ to the next power of two
if necessary, we may assume that $k$ is a power of two. All implicit constants in these sections depend only on $d$.

\subsection*{The stopping cubes}
Let $f$ and $g$ be bounded and compactly supported. Choose a dyadic
grid $\D$ with a cube $Q_0$ containing both supports.
We take the cubes to be half-open and use $|\cdot|_\infty$ for
distances between points and cubes. We write $\ell(Q)$ for the
side length of $Q$. Let $M$ be the uncentered Hardy--Littlewood
maximal operator over all cubes in $\R^d$.

Starting with $Q_0$, we construct a family $\Spar$ as follows.
For each selected cube $Q$ let $O_Q$ be the union of the three sets
\[
 \{M(f\ind_Q)>D\av{f}{Q}\},\quad
 \{M(g\ind_Q)>D\av{g}{Q}\},\quad
 \{M(f\ind_{3Q})>D\av{f}{3Q}\}.
\]
The last set will be used to estimate the contribution from outside
$Q$. By the weak type $(1,1)$ of $M$ we can fix $D$ so that
$|O_Q|\le |Q|/2$. Let $\C(Q)$ consist of the maximal dyadic
subcubes $R$ of $Q$ satisfying $9R\subset O_Q$. We call these
the stopping children of $Q$ and repeat the construction in each
of them. They cover $Q\cap O_Q$, since for each point in this set
every sufficiently small dyadic cube containing it satisfies the
selection condition. In particular,
\[
 \sum_{R\in\C(Q)}|R|\le\tfrac12|Q|,\qquad
 \sum_{\substack{Q\in\Spar\\Q\subseteq P}}|Q|\le2|P|
 \quad(P\in\D).
\]
Indeed, the sets left after removing the children from each $Q$
are disjoint and have measure at least $|Q|/2$. Thus $\Spar$ is
$1/2$-sparse.

Two consequences of this construction will be used repeatedly.
For $R\in\C(Q)$,
\[
 3\ell(R)\le\dist(x,O_Q^c)\le12\ell(R)\qquad(x\in3R).
\]
The lower bound follows from $9R\subset O_Q$. In fact,
$\dist(x,O_Q^c)\ge4\ell(R)$ for $x\in R$. For the upper bound
use a point of $O_Q^c$ in $9\widehat R$, where $\widehat R$ is the
dyadic parent of $R$. In particular, if $3R$ meets $3R'$ for two
children, their side lengths differ by a factor of at most four.

Also, if $\dist(P,O_Q^c)\le12\ell(P)$, then for $a\ge1$,
\begin{equation}\label{good}
 \int_{aP\cap V}|h|\lesssim_a |P|\av{h}{V},
 \qquad (h,V)=(f,Q),\ (g,Q),\ (f,3Q).
\end{equation}
Indeed, a fixed enlargement of $aP$ contains a point outside $O_Q$.
In particular the averages of $|f|$ and $|g|$ on $R$ are controlled
by their respective averages on $Q$. On the part of $Q$ left after
removing the children the same bounds hold pointwise almost
everywhere by differentiation.

\subsection*{The part of the pairing retained on each cube}
Keeping the children fixed, define
\begin{equation}\label{localform}
 D_Q(f,g)=\langle T(f\ind_{3Q}),g\ind_Q\rangle
 -\sum_{R\in\C(Q)}\langle T(f\ind_{3R}),g\ind_R\rangle .
\end{equation}
We also use this form with other arguments, always with the
children chosen from the original $f$ and $g$. Iteration gives
\[
 \langle Tf,g\rangle=\sum_{Q\in\Spar}D_Q(f,g).
\]
Indeed, each subtracted pairing is the first pairing on the
corresponding child. By $L^2$ boundedness its absolute value is
at most $C|R|\|f\|_\infty\|g\|_\infty$. The sum of the volumes
after $m$ stopping steps is at most $2^{-m}|Q_0|$, so the remainder
tends to zero and the series converges absolutely.

\subsection*{The contribution from outside the cube}
We want to replace $D_Q(f,g)$
by $D_Q(f\ind_Q,g\ind_Q)$. In \eqref{localform} the second argument is
already restricted to $Q$, and $3R\subseteq3Q$ for every child $R$.
Hence
\[
 D_Q(f,g)=D_Q(f\ind_Q,g\ind_Q)+D_Q(f\ind_{3Q\setminus Q},g).
\]
We claim that
\[
 |D_Q(f\ind_{3Q\setminus Q},g)|\lesssim
                 |Q|\av{f}{3Q}\av{g}{Q}.
\]
The points $x\in Q$ and $y\in3Q\setminus Q$ can be arbitrarily
close. We first explain how the subtraction in \eqref{localform}
allows us to apply \eqref{good} even at these small distances.

In the term of \eqref{localform} corresponding to a child $R$,
the variable $x$ is restricted to $R$ and $y$ to
$(3Q\setminus Q)\cap3R$. Writing these restrictions by means of
characteristic functions and bringing the sum inside the integral,
we obtain
\[
 D_Q(f\ind_{3Q\setminus Q},g)
 =\int_Q g(x)\int_{3Q\setminus Q} K(x-y)f(y)
 \left(1-\sum_{R\in\C(Q)}\ind_R(x)\ind_{3R}(y)\right)\,dy\,dx.
\]
To justify this identity, we may first restrict $g$ to the points of
$Q$ at distance greater than $\varepsilon$ from $\partial Q$.
The two supports are then separated. The estimate below is uniform
in $\varepsilon$, and we recover the original pairing by $L^2$
continuity as $\varepsilon\downarrow0$.

Fix $x\in Q$. Since the children are pairwise disjoint, at most
one term in the sum can be nonzero, even though the cubes $3R$ may
overlap. If $x$ belongs to no child, the factor in parentheses is
equal to $1$. In this case $x\notin O_Q$, since the children cover
$Q\cap O_Q$, and hence $\dist(x,O_Q^c)=0$.

If $x$ belongs to a child $R$, the factor in parentheses is
$1-\ind_{3R}(y)=\ind_{\R^d\setminus3R}(y)$. Thus only
$y\notin3R$ contribute to the integral. For these $y$ we have
$|x-y|_\infty\ge\ell(R)$, while the choice of $R$ gives
$\dist(x,O_Q^c)\le12\ell(R)$. Combining the two cases, we obtain
\[
 0\le 1-\sum_{R\in\C(Q)}\ind_R(x)\ind_{3R}(y)
 \le \ind_{\{\dist(x,O_Q^c)\le12|x-y|_\infty\}}.
\]
By the kernel size bound,
\[
 |D_Q(f\ind_{3Q\setminus Q},g)|
 \lesssim\int_Q |g(x)|
 \int_{\substack{y\in3Q\setminus Q\\
       \dist(x,O_Q^c)\le12|x-y|_\infty}}
 \frac{|f(y)|}{|x-y|_\infty^d}\,dy\,dx .
\]

The part with $|x-y|_\infty\ge\ell(Q)$ is bounded by
$|Q|^{-1}\big(\int_Q|g|\big)\big(\int_{3Q}|f|\big)$, which gives
the desired estimate. For $i=0,1,\ldots$ put $r=2^{-i}\ell(Q)$ and consider the pairs satisfying
\[
 r/2\le |x-y|_\infty<r.
\]
Partition $Q$ into dyadic cubes $P$ of side $r$. Keep a cube $P$
if at least one pair $(x,y)$ in this part of the integral has $x\in P$.
For this pair we have
\[
 \dist(P,O_Q^c)\le\dist(x,O_Q^c)\le12|x-y|_\infty\le12r.
\]
Thus \eqref{good} applies to $P$. Since $x\in P$ and
$|x-y|_\infty<r$ imply $y\in3P$, the contribution from $P$ is at most
\[
 \frac{2^d}{r^d}\left(\int_P|g|\right)
                  \left(\int_{3P\cap3Q}|f|\right)
 \lesssim |P|\av{g}{Q}\av{f}{3Q}.
\]
Here we applied \eqref{good} with $a=1$ to the first integral
and with $a=3$ to the second, and used $r^d=|P|$. The second
application explains the stopping condition involving $M(f\ind_{3Q})$.

The gain in summing over $P$ comes from the fact that $y\notin Q$.
Indeed, $\dist(x,\partial Q)<r$, so the closure of $P$ meets a face
of $Q$. Along each of the $2d$ faces there are only
$(\ell(Q)/r)^{d-1}$ cubes of side $r$ in the partition. Hence
\[
 \sum_P |P|\le 2d\left(\frac{\ell(Q)}r\right)^{d-1}r^d
             =2d\,\frac{r}{\ell(Q)}|Q|.
\]
It follows that the contribution at scale $r=2^{-i}\ell(Q)$ is at most
$C2^{-i}|Q|\av{f}{3Q}\av{g}{Q}$. Summing this geometric series in $i$
proves the claim.

We have therefore reduced the problem to
\[
 |\langle Tf,g\rangle|\le
 \sum_{Q\in\Spar}|D_Q(f\ind_Q,g\ind_Q)|
 +C\sum_{Q\in\Spar}|Q|\av{f}{3Q}\av{g}{Q}.
\]
The second sum has the usual linear weighted bound.

\subsection*{A local estimate from weak type bounds}
We next estimate $D_Q$ when the second argument is a function $h$
supported in $Q$. The stopping children are still those of the
original pair $f,g$. We will apply the estimate to differences of
averages of $g$. Their supremum norms can be large, but their
integrals over whole children are controlled.

Suppose that for an integer $l\ge1$,
\[
 \|h\|_\infty\le C_d^{2l+2}\av{g}{Q},\qquad
 \int_R|h|\le2\int_R|g|\quad (R\in\C(Q)),\qquad
 |h|\le 2|g|\quad\text{off the children}.
\]
Here $C_d$ is a fixed dimensional constant. We claim that
\begin{equation}\label{localmass}
 |D_Q(f\ind_Q,h)|\lesssim
 l\av{f}{Q}\left(\int_Q|g|\right)^{1/4}\|h\|_1^{3/4}.
\end{equation}

We adapt the proof of \cite[Theorem~3.1]{Revista}. Choose $p$ by
$p'=4l$ and recall the maximal operator
\[
 M_{p',T}f(x)=\sup_{U\ni x}
 \left(\frac1{|U|}\int_U
 |T(f\ind_{\R^d\setminus3U})|^{p'}\right)^{1/p'},
\]
where the supremum runs over all cubes containing $x$. By Seeger's
weak type estimate \cite{See} and the proof of
\cite[Corollary~3.4]{Revista},
\[
 \|T\|_{L^1\to L^{1,\infty}}\lesssim1,\qquad
 \|M_{p',T}\|_{L^1\to L^{1,\infty}}\lesssim p'.
\]
Both estimates are independent of $k$.

Start with $P=Q$. We will continue the recursion only on dyadic
subcubes $P$ of $Q$ that are contained in no $R\in\C(Q)$.
For every such $P$, maximality of the children implies
$9P\not\subset O_Q$. Moreover, each child meeting $P$ is contained
in $P$. Thus \eqref{good} and the assumptions on $h$ give
\[
 \av{f\ind_Q}{3P}\lesssim\av{f}{Q},\qquad
 \int_P|h|\le2\int_P|g|\lesssim |P|\av{g}{Q}.
\]
Write $L(P)=\langle T(f\ind_{3P\cap Q}),h\ind_P\rangle$.
In $P$ form the set
\[
 E=\{x\in P:|T(f\ind_{3P\cap Q})(x)|+
       M_{p',T}(f\ind_{3P\cap Q})(x)>A p'\av{f}{Q}\}.
\]
By the weak type bounds we can choose $A$ so that
$|E|\le2^{-d-2}|P|$. Take the maximal dyadic subcubes $J$ of $P$
for which $|E\cap J|>2^{-d-1}|J|$. They cover $E$ up to a null set
and their volumes sum to at most $|P|/2$.

Adjoin to the cubes $J$ all the children $R\in\C(Q)$ contained
in $P$. Keep only the maximal cubes $U$ of the combined collection.
Each $U$ meets $P\setminus E$ in positive measure. Indeed, if $U$
is one of the $J$, the density bound on its dyadic parent gives
$|E\cap U|\le |U|/2$. Otherwise $U$ is contained in no $J$, so
$|E\cap U|\le2^{-d-1}|U|$.

Since $3U\subseteq3P$, the definition of $M_{p',T}$ gives
\[
 \avp{T(f\ind_{(3P\setminus3U)\cap Q})}{U}{p'}
 \le A p'\av{f}{Q}.
\]
Off the cubes $U$ we have the same pointwise bound for
$|T(f\ind_{3P\cap Q})|$ almost everywhere. Applying H\"older's
inequality on $P$ to these disjoint pieces, we obtain
\begin{align*}
 \left|L(P)-\sum_U L(U)\right|
 &\lesssim p'\av{f}{Q}|P|\avp{h}{P}{p}\\
 &\lesssim l\av{f}{Q}\av{g}{Q}^{1/4}|P|^{1/4}
                         \left(\int_P|h|\right)^{3/4}.
\end{align*}
For the second inequality we used
\[
 \avp{h}{P}{p}\le\|h\|_\infty^{1/p'}\av{h}{P}^{1/p}
 \lesssim\av{g}{Q}^{1/4}\av{h}{P}^{3/4}.
\]
Here $(2l+2)/p'\le1$, and for the power $1/p-3/4\ge0$ we used
$\av{h}{P}\lesssim\av{g}{Q}$.

If $U\in\C(Q)$ we stop, even when $U$ is also one of the $J$.
Its pairing $L(U)$ is precisely a term subtracted in
\eqref{localform}. We continue on the other cubes $U$, which
occupy at most half of $P$. No step can pass below a prescribed
child, by maximality in the combined collection.

At step $m$, starting with $Q$ at step zero, the cubes $P$ on
which we apply the estimate are disjoint and have total volume
at most $2^{-m}|Q|$. Hence
\[
 \sum_P |P|^{1/4}\left(\int_P|h|\right)^{3/4}
 \le 2^{-m/4}|Q|^{1/4}\|h\|_1^{3/4}.
\]
The differences $L(P)-\sum_U L(U)$ telescope to $D_Q(f\ind_Q,h)$.
Indeed, the pairings still to be expanded and those on children
inside the remaining cubes have total absolute value bounded by
$C2^{-m}|Q|\|f\|_\infty\|h\|_\infty$ by $L^2$ boundedness.
Summing the geometric series proves \eqref{localmass}.

\subsection*{Interchanging the functions}
Let $\widetilde D_Q$ be the form obtained by replacing $T$ in
\eqref{localform} by its transpose and keeping the same children
$R\in\C(Q)$. We claim that
\[
 |D_Q(f\ind_Q,g\ind_Q)-\widetilde D_Q(g\ind_Q,f\ind_Q)|
 \lesssim |Q|\av{f}{Q}\av{g}{Q}.
\]
The first pairings agree. In both sums we first cancel the common
pairing on $R\times R$ for each child $R$. The remaining terms
are absolutely convergent kernel integrals. Indeed, the boundary
strip argument above with $R$ in place of $Q$ and both inputs
equal to one on $3R$ gives
\[
 \int_R\int_{3R\setminus R}|K(x-y)|\,dy\,dx\lesssim |R|,
\]
and the volumes of the children are summable.

In $Q\times Q$, with coordinates $(x,y)$, the original subtractions
remove respectively
\[
 \bigcup_{R\in\C(Q)}R\times(3R\cap Q),\qquad
 \bigcup_{R\in\C(Q)}(3R\cap Q)\times R .
\]
If $(x,y)$ lies only in the first union, then $x\in R$ and
$y\in3R\cap Q$. Since $3R\subset O_Q$, we have $y\in R'$ for
a child $R'$ with $\ell(R')\ge\ell(R)/4$. Also $x\notin3R'$,
so $|x-y|_\infty\ge\ell(R')$. The size estimate bounds this part by
\[
 C\sum_{R\in\C(Q)}\frac1{|R|}\left(\int_R|g|\right)
                   \left(\int_{3R\cap Q}|f|\right)
 \lesssim |Q|\av{f}{Q}\av{g}{Q}
\]
by \eqref{good}. The other difference is estimated in the same
way with $f$ and $g$ interchanged. This proves the claim.

Thus we may put the function to be decomposed in the second
argument before applying \eqref{localmass}. The transpose has angular
function $\Omega(-\theta)$ and satisfies the same weak type estimates.
The proof of \eqref{localmass} for the transpose uses only the bounds
in \eqref{good} with $V=Q$, which are available for both inputs.

\section{Two estimates on each selected cube}\label{pieces}
Fix $Q\in\Spar$. We keep $f\ind_Q$ fixed and decompose $g\ind_Q$.
Write $d\mu=|g|\,dx$. We may suppose that $\av{f}{Q}$ and
$\av{g}{Q}$ are positive, since otherwise the interior pairing
vanishes.

\subsection*{Averaging on successive stopping cubes}
Put $\C_0(Q)=\{Q\}$ and define
\[
 \C_{l+1}(Q)=\bigcup_{P\in\C_l(Q)}\C(P).
\]
Thus $\C_l(Q)$ is the family of cubes obtained from $Q$ by taking
stopping children $l$ times. On these cubes we average $g$ itself,
retaining its sign. More precisely, put
\[
 g_l=\sum_{W\in\C_l(Q)}
      \left(\frac1{|W|}\int_W g\right)\ind_W
     +g\ind_{Q\setminus\bigcup_{W\in\C_l(Q)}W}.
\]
At each stopping step the average of $|g|$ increases by at most a
dimensional factor. If a point leaves the construction before
step $l$, we use the pointwise bound off the children of the last
cube containing it. Thus $\|g_l\|_\infty\le C_d^{l+1}\av{g}{Q}$.

For $l=1,2,4,\ldots,k$ put $J_lg=g_{2l}-g_l$. The telescoping
identity is
\[
 g\ind_Q=g_1+\sum_l J_lg+(g\ind_Q-g_{2k}).
\]
In particular $g_1$ averages $g$ on the stopping children of $Q$.
Hereafter all sums in $l$ are over these powers of two.
The difference $J_lg$ vanishes outside the union of $\C_l(Q)$ and
\[
 \|J_lg\|_\infty\le C_d^{2l+2}\av{g}{Q},\qquad
 \int_W J_lg=0,\qquad \int_W|J_lg|\le2\mu(W)
 \quad(W\in\C_l(Q)).
\]
Indeed, both averaging operations preserve the integral over $W$
and neither increases the integral of the absolute value there.
The last two properties also hold for $g\ind_Q-g_{2k}$ on every
$W\in\C_{2k}(Q)$.

Our goal is to estimate $D_Q(f\ind_Q,g\ind_Q)$. Substituting the
decomposition of $g\ind_Q$ into the second argument, we obtain
\[
 D_Q(f\ind_Q,g\ind_Q)
 = D_Q(f\ind_Q,g_1)+\sum_l D_Q(f\ind_Q,J_lg)
   +D_Q(f\ind_Q,g\ind_Q-g_{2k}).
\]
The first term can be estimated directly by \eqref{localmass} with
$l=1$. We begin with the middle sum. Since $\|J_lg\|_1\le2\mu(Q)$,
applying \eqref{localmass} to each $J_lg$ and summing gives a factor
$\sum_l l=2k-1$. Our aim, however, is to obtain a factor $\sqrt{k}$
in the final weighted estimate. We therefore seek a second estimate
for the terms in this sum.

The cubes $W\in\C_l(Q)$ are pairwise disjoint and $J_lg$ vanishes
outside their union. Hence
\[
 D_Q(f\ind_Q,J_lg)=\sum_{W\in\C_l(Q)}D_Q(f\ind_Q,(J_lg)\ind_W).
\]
The advantage of treating each $W$ separately is that $\int_W J_lg=0$.
We can therefore use the oscillation of the kernel as $x$ varies
over $W$. This gives a particularly good estimate when $W$ is small
compared with the stopping child of $Q$ containing it. The same
argument applies to the remainder $g\ind_Q-g_{2k}$, since it has
integral zero on each $W\in\C_{2k}(Q)$.

\subsection*{An estimate for \texorpdfstring{$D_Q(f\ind_Q,(J_lg)\ind_W)$}{D\_Q(f 1\_Q, (J\_l g) 1\_W)}}
For each $W\in\C_l(Q)$ let $R\in\C(Q)$ be the unique stopping
child of $Q$ containing $W$. Thus $W\in\C_{l-1}(R)$, with $W=R$ when $l=1$. By
\eqref{localform}, on this part of the pairing we have exactly
\[
 D_Q(f\ind_Q,(J_lg)\ind_W)
 =\int_W J_lg(x)\int_{Q\setminus3R}K(x-y)f(y)\,dy\,dx.
\]
The domain of the inner integral is independent of $x\in W$.
We can therefore subtract $K(x_W-y)$ from $K(x-y)$, where $x_W$
is the center of $W$.

Divide $Q\setminus3R$ into annuli
$r/2<|x_W-y|_\infty\le r$ with $r$ dyadic. Only the lengths
$\ell(R)\le r\le\ell(Q)$ occur. The cube of side $2r$ centered at
$x_W$ satisfies the hypothesis of \eqref{good}, since
$\dist(x_W,O_Q^c)\le12\ell(R)$. Hence the integral of $|f|$ on
each annulus is at most $C r^d\av{f}{Q}$.

For $x\in W$ and $y\notin3R$ both $|x-y|_\infty$ and
$|x_W-y|_\infty$ are at least $\ell(R)$. Their difference in
absolute value is at most $\ell(W)/2\le\ell(R)/2$. Thus $|x-y|$
and $|x_W-y|$ are comparable to $r$, even when $W=R$. The directions of
$x-y$ and $x_W-y$ differ by at most $C_d\ell(W)/r$, and the
radial factors differ by at most $C_d\ell(W)r^{-d-1}$. Using
$\Lip(\Omega)\le2^k$ and also the size bound, we obtain
\[
 |K(x-y)-K(x_W-y)|
 \lesssim r^{-d}\min\{1,2^k\ell(W)/r\}.
\]
Consequently,
\[
 |D_Q(f\ind_Q,(J_lg)\ind_W)|
 \lesssim \av{f}{Q}\mu(W)
 \sum_{\ell(R)\le r\le\ell(Q)}\min\{1,2^k\ell(W)/r\}.
\]

Write $j(P)=-\log_2\ell(P)$ for the dyadic generation of $P$.
When $j(W)-j(R)>2k$, the last sum is at most
$C2^k\ell(W)/\ell(R)\lesssim 2^{-k}$. We therefore retain the set
\[
 E_{Q,l}=\bigcup_{R\in\C(Q)}
   \ \bigcup_{\substack{W\in\C_{l-1}(R)\\j(W)-j(R)\le2k}}W .
\]
For the remainder $g\ind_Q-g_{2k}$ we have
$j(W)-j(R)\ge2k-1$ on every $W\in\C_{2k}(Q)$. The same reasoning
bounds the sum over radii by $C2^{-k}$ there as well. Since the
cubes $W$ at each step are disjoint, the total contribution of
the discarded cubes and the remainder is at most
$C(k+1)2^{-k}\av{f}{Q}\mu(Q)$.

For a retained cube the number of radii is $1+j(R)-j(Q)$. The
sum is also $O(k)$, since the terms for $r>2^k\ell(W)$ form a
geometric series and $\ell(W)\le\ell(R)$. Accordingly, put
\[
 n_Q(x)=\min\{k,j(R)-j(Q)\}\quad(x\in R\in\C(Q)),
 \qquad n_Q(x)=0\quad\text{off the children}.
\]
The restriction in $E_{Q,l}$ concerns the last $l-1$ stopping
steps, whereas $n_Q$ measures the first one. For $l=1$ we retain
every child of $Q$.

\subsection*{The two bounds for the same coefficient}
Define
\[
 c_{Q,l}=\frac{|D_Q(f\ind_Q,(J_lg)\ind_{E_{Q,l}})|}{\av{f}{Q}} .
\]
We will use the estimates
\begin{align}
 |D_Q(f\ind_Q,g\ind_Q)|&\lesssim
    \av{f}{Q}\left(\mu(Q)+\sum_l c_{Q,l}\right),\label{mainlocal}\\
 c_{Q,l}&\lesssim l\,\mu(Q)^{1/4}\mu(E_{Q,l})^{3/4},\label{mass}\\
 c_{Q,l}&\lesssim\int_{E_{Q,l}}n_Q\,d\mu .\label{length}
\end{align}
Summing the kernel estimate over the retained cubes gives
\eqref{length}. The sum over countably many disjoint $W$ is
justified by $L^2$ continuity.

For \eqref{mass} apply \eqref{localmass} to
$h=(J_lg)\ind_{E_{Q,l}}$. The function $h$ vanishes off the
children of $Q$. Each child $R$ contains whole cubes $W$ from the
definition of $E_{Q,l}$, so that
\[
 \int_R|h|\le2\mu(R\cap E_{Q,l}),\qquad
 \|h\|_1\le2\mu(E_{Q,l}).
\]
Together with the supremum bound for $J_lg$, this verifies all
the hypotheses and proves \eqref{mass}. Finally $g_1$ satisfies
the same hypotheses with $l=1$ and $\|g_1\|_1\le\mu(Q)$. Thus
\[
 |D_Q(f\ind_Q,g_1)|\lesssim\av{f}{Q}\mu(Q).
\]
Combining this with the bounds for the discarded cubes and the
remainder proves \eqref{mainlocal}.

\subsection*{Decomposing the first function}
The comparison with the transpose in Section~\ref{stopping} allows us to start
with $\widetilde D_Q(g\ind_Q,f\ind_Q)$. Thus for $d\mu=|f|\,dx$ we take
\[
 c_{Q,l}=\frac{|\widetilde D_Q(g\ind_Q,(J_lf)\ind_{E_{Q,l}})|}
                    {\av{g}{Q}},
\]
where $f_l$ and $J_lf$ are defined by the same formulas as for $g$.
The bounds \eqref{mass} and \eqref{length} hold with this measure,
and for the original form we obtain
\[
 |D_Q(f\ind_Q,g\ind_Q)|\lesssim
      \av{g}{Q}\left(\mu(Q)+\sum_l c_{Q,l}\right).
\]
Indeed, the error from interchanging the functions is bounded by
$C\av{g}{Q}\mu(Q)$. We will decide separately on each $Q$ which
of the two decompositions to use.

\section{Counting stopping steps and estimating the weighted square}\label{counting}

Consider the cubes on which we decompose $g$, so that $d\mu=|g|\,dx$.
Fix a dyadic cube $P$ and a finite subfamily $\A$ of selected cubes
$Q\subseteq P$ with positive averages of $|f|$ and $|g|$. The part of
\eqref{mainlocal} involving the coefficients $c_{Q,l}$ leads to the sum
\[
 \sum_{Q\in\A}\av{f}{Q}\sum_l c_{Q,l}
 =\int_P |f|\left(\sum_{Q\in\A}\frac{\ind_Q}{|Q|}\sum_l c_{Q,l}\right)dx.
\]
We estimate the function in parentheses in $L^2(\sigma)$, where
$\sigma=w^{-1}$. Suppose that
\[
 \av{g}{Q}\sigma_Q\le B\qquad(Q\in\A).
\]
We will prove
\begin{equation}\label{test}
 \N{\sum_{Q\in\A}\frac{\ind_Q}{|Q|}\sum_l c_{Q,l}}^2
 \lesssim Bk M_P,\qquad M_P=\sum_{\substack{U\in\Spar\\U\subseteq P}}\mu(U).
\end{equation}
The sum defining $M_P$ includes every stopping cube in $P$, since
the chains starting at $Q\in\A$ can pass through cubes outside $\A$.
For the cubes on which we decompose $f$ the same argument works
with $d\mu=|f|\,dx$ and $w$ in place of $\sigma$.

\subsection*{Counting the stopping steps}
First we use \eqref{length}. We want to count together the first
steps of many chains, including chains of different lengths.
Divide the generations into intervals
\[
 I_i=[2ki,2k(i+1)),\qquad
 \A_i=\{Q\in\A:j(Q)\in I_i\},\qquad i\in\mathbb Z.
\]
For each $x$ let $L_i(x)$ be the largest $l$ for which $x\in E_{Q,l}$
for some $Q\in\A_i$, and put $L_i(x)=0$ if there is no such $l$.
We claim that
\begin{equation}\label{count}
 \sum_{Q\in\A_i} n_Q(x)\le3k,\qquad
 \sum_i\int_P L_i\,d\mu\le3M_P .
\end{equation}

For the first bound fix $x$. If $x$ belongs to a stopping child
$R$ of $Q$, then $n_Q(x)$ counts the first $\min(k,j(R)-j(Q))$
integers in $[j(Q),j(R))$. These intervals are disjoint along the
chain through $x$, since every smaller stopping cube containing
$x$ lies in $R$. For $Q\in\A_i$ all the integers counted belong to
$[2ki,2k(i+1)+k)$.

For each $i$ with $L_i(x)>0$, choose one $Q\in\A_i$ attaining the
maximum. Starting from $Q$, count its $L_i(x)$ successive stopping
descendants containing $x$, beginning with its child $R$.
By the definition of $E_{Q,l}$ all their generations lie between
$j(R)$ and $j(R)+2k$.

How often can one descendant $U$ be counted? If $j(U)\in I_m$,
then $j(R)\in I_{m-1}\cup I_m$. We have chosen at most two starting
cubes $Q$ with $j(Q)$ in these two intervals. There may also be
a first step from an earlier interval to $R$. There is at most one
such step, since it crosses the left endpoint of $I_{m-1}$ on the
chain through $x$. Thus
\[
 \sum_i L_i(x)\le3\sum_{\substack{U\in\Spar\\U\subseteq P}}\ind_U(x).
\]
Integration proves the second inequality in \eqref{count}.

It follows from \eqref{length} and \eqref{count} that
\begin{equation}\label{coeffsum}
 \sum_{\substack{Q\in\A_i\\Q\subseteq K}} c_{Q,l}\lesssim k\mu(K)
 \quad\text{for every }i,K,l,\qquad
 \sum_{Q\in\A}\sum_l l c_{Q,l}\lesssim kM_P.
\end{equation}
For the first bound integrate $\sum_{Q\in\A_i}n_Q$ over $K$.
For the second, the powers of two $l$ with $x\in E_{Q,l}$ sum to
at most $2L_i(x)$ when $Q\in\A_i$. Therefore
\[
 \sum_{Q\in\A_i}\sum_l l c_{Q,l}
 \lesssim\int_P 2L_i(x)\sum_{Q\in\A_i}n_Q(x)\,d\mu(x)
 \le 6k\int_P L_i\,d\mu.
\]
It remains to sum over $i$.

\subsection*{An elementary weighted estimate}
Put $z_Q=B|Q|^2/\sigma(Q)$. Our assumption on $B$ gives
$z_Q\ge\mu(Q)$. This choice is useful because the $\sigma$-integral
of $z_Q\ind_Q/|Q|$ is $B|Q|$. For any subfamily $\V\subseteq\A$
and any numbers $0\le d_Q\le t z_Q$, we have
\begin{equation}\label{easy}
 \N{\sum_{Q\in\V}d_Q\frac{\ind_Q}{|Q|}}^2
 \le 2\sum_{Q\in\V}\frac{d_Q}{|Q|}
       \sum_{\substack{J\in\V\\J\subseteq Q}}Bt|J|
 \le 4Bt\sum_{Q\in\V}d_Q .
\end{equation}
Indeed, only nested cubes contribute to the square. For
$J\subseteq Q$ the summand for $Q$ is constant on $J$, while
the integral of the summand for $J$ is at most $Bt|J|$.
The last inequality follows from $\sum_{J\subseteq Q}|J|\le2|Q|$.

\subsection*{Grouping the cubes}
The first estimate in \eqref{coeffsum} will be useful for small
$l$ and the second for large $l$. We decide where to split the sum
by taking account of how much of the mass of $Q$ reaches each
depth $l$. For each $Q$ choose a power of two $a_Q$ such that
\[
 a_Q\le\max_l\,l\left(\frac{\mu(E_{Q,l})}{z_Q}\right)^{9/8}<2a_Q .
\]
We omit cubes for which the maximum is zero, since all their
coefficients vanish by \eqref{mass}. We may have $a_Q<1$.
The exponent $9/8$ is chosen to make two geometric series converge,
as we explain at the end of the section.

Work separately in each $\A_i$. Begin with its maximal cubes $K$.
For each such $K$, start a new group at every maximal proper
subcube $J\in\A_i$ with $a_J>a_K$ and repeat. Let $\K$ be the
collection of all starting cubes. Assign $Q\in\A_i$ to the smallest
$K\in\K\cap\A_i$ containing it and denote by $\mathcal G(K)$ the
cubes assigned to $K$. Thus $a_Q\le a_K$ on $\mathcal G(K)$, and
along any descending chain of starting cubes in the same interval
the numbers $a_K$ at least double.

We claim that
\begin{equation}\label{group}
 c_{Q,l}\lesssim a_K^{2/3}l^{1/3}z_Q\quad(Q\in\mathcal G(K)),
 \qquad \sum_{K\in\K}a_K z_K\lesssim M_P .
\end{equation}
For the first bound use $\mu(Q)\le z_Q$ in \eqref{mass}. Since
$(3/4)/(9/8)=2/3$, we obtain
\[
 c_{Q,l}\lesssim l z_Q\left(\frac{\mu(E_{Q,l})}{z_Q}\right)^{3/4}
 \le l z_Q(2a_K/l)^{2/3}.
\]
For each $K$ choose a maximizing $l=l_K$ in the definition of $a_K$.
Raising the lower inequality in that definition to the power $8/9$
gives
\[
 a_Kz_K\le a_K^{1/9}l_K^{8/9}\mu(E_{K,l_K}).
\]
When $K\in\A_i$ and $x\in E_{K,l_K}$, we have
$a_K\le l_K\le L_i(x)$. The doubling along chains now gives
\[
 \sum_{\substack{K\in\K\cap\A_i\\x\in E_{K,l_K}}}
        a_K^{1/9}l_K^{8/9}
 \le L_i(x)^{8/9}\sum_{a\le L_i(x)}a^{1/9}
 \lesssim L_i(x),
\]
where $a$ runs through powers of two. Integrating and summing over
$i$ proves the second bound in \eqref{group} by \eqref{count}.

\subsection*{Orthogonality}
Put
\[
 \phi_{K,l}=\sum_{Q\in\mathcal G(K)}c_{Q,l}\frac{\ind_Q}{|Q|},
 \qquad \phi_K=\sum_l\phi_{K,l},\qquad
 m_K=\frac1{\sigma(K)}\int_K\phi_K\,d\sigma .
\]
The reason for grouping the cubes in this way is that if
$K'\subsetneq K$ are starting cubes, then $\phi_K$ is constant
on $K'$. Indeed, if the two generations are in the same interval,
the group of $K$ ends before $K'$. If they are in different
intervals, every cube of $\mathcal G(K)$ has larger side length
than $K'$. In either case, each cube of $\mathcal G(K)$ meeting
$K'$ contains it.

It follows that the functions $\phi_K-m_K\ind_K$ are pairwise
orthogonal in $L^2(\sigma)$. In fact, on the smaller cube $K'$
one function is constant and the other has $\sigma$-integral zero.
Since subtracting the average on $K$ decreases the norm, we get
\begin{equation}\label{orthogonal}
 \N{\sum_K\phi_K}^2\le
 2\sum_K\N{\phi_K}^2+2\N{\sum_Km_K\ind_K}^2.
\end{equation}

\subsection*{Estimating the two terms}
For $l\le a_K$, \eqref{mass} gives $c_{Q,l}\lesssim l z_Q$.
Apply \eqref{easy} to $\mathcal G(K)$ and use \eqref{coeffsum} to get
\[
 \N{\phi_{K,l}}^2\lesssim Bl\sum_{Q\in\mathcal G(K)} c_{Q,l}
 \lesssim Blk\mu(K).
\]
Summing the norms over these $l$ gives at most
$C(Bka_K\mu(K))^{1/2}$. For $l>a_K$, use \eqref{group} in
\eqref{easy} to obtain
\[
 \N{\phi_{K,l}}^2\lesssim
 B(a_K/l)^{2/3}\sum_{Q\in\mathcal G(K)} l c_{Q,l}.
\]
By Cauchy--Schwarz in $l$, the square of the sum of these norms is
at most $CB\sum_{Q\in\mathcal G(K)}\sum_l l c_{Q,l}$, since
$\sum_{l>a_K}(a_K/l)^{2/3}\lesssim1$. Thus
\[
 \sum_K\N{\phi_K}^2\lesssim Bk\sum_Ka_K\mu(K)
      +B\sum_{Q\in\A}\sum_l l c_{Q,l}\lesssim BkM_P ,
\]
where we used $\mu(K)\le z_K$, \eqref{group} and \eqref{coeffsum}.

It remains to estimate the averages. By \eqref{group} and sparseness,
\[
 \int_K\phi_K\,d\sigma\lesssim B a_K^{2/3}
      \sum_{l\le k}l^{1/3}\sum_{Q\in\mathcal G(K)} |Q|
 \lesssim B a_K^{2/3} k^{1/3}|K|.
\]
Hence $m_K|K|\lesssim a_K^{2/3}k^{1/3}z_K$. For a fixed value
$a_K=a$ apply \eqref{easy} with $d_K=m_K|K|$. This gives
\[
 \N{\sum_{K:\,a_K=a} m_K\ind_K}^2
 \lesssim B a^{4/3}k^{2/3}\sum_{K:\,a_K=a}z_K
 = Bk(a/k)^{1/3}\sum_{K:\,a_K=a}a_K z_K .
\]
Sum the norms in $a$ by Cauchy--Schwarz. Since $a_K\le k$ and
$\sum_{a\le k}(a/k)^{1/3}\lesssim1$ over powers of two, the second
estimate in \eqref{group} gives
$\N{\sum_Km_K\ind_K}^2\lesssim BkM_P$. Inserting both bounds in
\eqref{orthogonal} proves \eqref{test}.

To see the choice of exponent, replace $9/8$ by $\beta$. The
sum over the starting cubes in the proof of \eqref{group} is
geometric if $1-1/\beta>0$. The first bound in \eqref{group}
then has the factor $a_K^\theta l^{1-\theta}$, where
$\theta=(3/4)/\beta$. The last sum over $a$ requires $2\theta-1>0$.
Thus any $1<\beta<3/2$ works.

\section{The weighted summation}\label{summation}

We first dispose of the boundary terms and the first term of
\eqref{mainlocal}. For every sparse family $\Spar$,
\begin{equation}\label{usual}
 \sum_{Q\in\Spar}|Q|\av{f}{3Q}\av{g}{3Q}
 \lesssim [w]_{A_2}\|f\|_{L^2(w)}\|g\|_{L^2(\sigma)}.
\end{equation}
To see this, cover $3Q$ by a cube $I$ of comparable size in one of
a fixed finite number of dyadic grids. On $I$ we have
\[
 \av{f}{I}\av{g}{I}
 \le [w]_{A_2}\left(\frac1{\sigma(I)}\int_I |f|\right)
               \left(\frac1{w(I)}\int_I |g|\right).
\]
The two factors on the right are bounded on $I$ by the dyadic
maximal functions of $|f|/\sigma$ and $|g|/w$ with respect to
$\sigma$ and $w$, respectively. Integrate their product over the
disjoint sparse subsets of the cubes $Q$. Cauchy--Schwarz with
the reciprocal weights and the dyadic maximal theorem prove
\eqref{usual}. Either average on the left may be taken over $Q$
at the cost of a dimensional constant.

\subsection*{Choosing the function to decompose}
Work on a finite subfamily of $\Spar$ on which both averages are
positive. To use \eqref{test} we need control of
$\av{g}{Q}\sigma_Q$ or $\av{f}{Q}w_Q$. For this purpose put
\[
 p_Q(f)=\frac{1}{\sigma(Q)}\int_Q|f|,\qquad
 p_Q(g)=\frac{1}{w(Q)}\int_Q|g|.
\]
For example, $\av{g}{Q}\sigma_Q=p_Q(g)w_Q\sigma_Q
\le [w]_{A_2}p_Q(g)$.

Begin with the maximal cubes of the finite family. Inside each
such $P$ select the maximal proper subcubes $Q$ of the family
with $p_Q(g)>2p_P(g)$, and repeat. Denote the resulting family
of principal cubes by $\F_g$, including the initial cubes. Define
$\F_f$ in the same way using $p_Q(f)$. Let $\pi_gQ$ and $\pi_fQ$
be the smallest cubes of the respective families containing $Q$.
By construction
\[
 p_Q(g)\le2p_{\pi_gQ}(g),\qquad p_Q(f)\le2p_{\pi_fQ}(f).
\]
Write $p^*(g)=M^\D_w(|g|/w)$ and
$p^*(f)=M^\D_\sigma(|f|/\sigma)$, where the subscript indicates
the measure in the dyadic averages. Along any chain of principal
cubes the corresponding values more than double. Consequently
\begin{equation}\label{geom}
 \sum_{P\in\F_g}p_P(g)\ind_P\le2p^*(g),\qquad
 \sum_{P\in\F_g}p_P(g)^2w(P)\lesssim\|g\|_{L^2(\sigma)}^2.
\end{equation}
For the second estimate, integrate the square of the first one
against $w$ and use the dyadic maximal theorem. The corresponding
bounds for $f$ hold with $w$ and $\sigma$ interchanged.

Since both principal cubes contain $Q$, they are nested. We
decompose $g$ if $\pi_fQ\subseteq\pi_gQ$, and $f$ otherwise.
For $P\in\F_g$ let
\[
 \mathcal A(P)=\{Q:\pi_fQ\subseteq\pi_gQ=P\}.
\]
On this family $\av{g}{Q}\sigma_Q\le2p_P(g)[w]_{A_2}$, so we
can use \eqref{test} with $B=2p_P(g)[w]_{A_2}$.

\subsection*{Summing over the principal cubes}
The cubes $P$ may overlap. In estimating the pairing for each
$P$ we use only the principal cubes of $f$ assigned to it. Put
\[
 \gamma_P=\sup_{\substack{J\in\F_f\\\pi_gJ=P}} p_J(f)\ind_J,
\]
where the empty supremum is zero. If $Q\in\mathcal A(P)$ and
$J=\pi_fQ$, then $Q\subseteq J\subseteq P$ and $\pi_gJ=P$.
Indeed, any smaller principal cube of $g$ containing $J$ would
also contain $Q$. Hence
\[
 \av{f}{Q}=p_Q(f)\sigma_Q\le2p_J(f)\sigma_Q
 \le\frac{2}{|Q|}\int_Q\gamma_P\,d\sigma .
\]
Each $J\in\F_f$ occurs for only one $P$. Bounding the square
of a supremum by the sum of the squares and using \eqref{geom}
for $f$, we get
\[
 \sum_{P\in\F_g}\|\gamma_P\|_{L^2(\sigma)}^2
 \le\sum_{J\in\F_f}p_J(f)^2\sigma(J)\lesssim\|f\|_{L^2(w)}^2.
\]
Cauchy--Schwarz in the integral and then in $P$, followed by
\eqref{test} with $d\mu=|g|\,dx$, gives
\begin{align*}
 \sum_{P\in\F_g}\sum_{Q\in\mathcal A(P)}\av{f}{Q}\sum_l c_{Q,l}
 &\le 2\sum_{P\in\F_g}\int\gamma_P
       \sum_{Q\in\mathcal A(P)}\frac{\ind_Q}{|Q|}\sum_l c_{Q,l}\,d\sigma\\
 &\lesssim\|f\|_{L^2(w)}
   \left(k[w]_{A_2}\sum_{P\in\F_g} p_P(g)M_P\right)^{1/2}.
\end{align*}
Finally, recall that $M_P$ sums $\mu(U)$ over all stopping cubes
$U\subseteq P$. Interchanging the sums and using \eqref{geom},
we obtain
\begin{align*}
 \sum_{P\in\F_g}p_P(g)M_P
 &=\sum_{U\in\Spar}\mu(U)
       \sum_{\substack{P\in\F_g\\P\supseteq U}}p_P(g)\\
 &\le 2\sum_{U\in\Spar}\mu(U)\inf_U p^*(g)\\
 &\le2\sum_{U\in\Spar}|U|\av{g}{U}\av{p^*(g)}{U}
 \lesssim [w]_{A_2}\|g\|_{L^2(\sigma)}^2.
\end{align*}
The last step follows from \eqref{usual} and the bound for
$\|p^*(g)\|_{L^2(w)}$. Thus the contribution from the cubes on
which we decompose $g$ is at most
\[
 C_d\sqrt{k}\,[w]_{A_2}\|f\|_{L^2(w)}\|g\|_{L^2(\sigma)}.
\]
For $\pi_gQ\subsetneq\pi_fQ$ we use the last part of
Section~\ref{pieces} with $d\mu=|f|\,dx$. Interchanging $f,g$
and $w,\sigma$ in the summation gives the same bound. Adding the
two estimates and letting the finite family increase to $\Spar$
proves \eqref{smoothbound} by duality and density. In view of
Section~\ref{rough}, this proves the upper bounds in
Theorem~\ref{main}. \hfill$\square$

\section{Maximal truncations and the proof of Theorem~\ref{maximal}}\label{maxproof}

For the maximal truncation the choice of radius depends on the
point where the operator is evaluated. After transposition this
choice depends on the variable of integration. To keep the
cancellation needed in Section~\ref{pieces}, we separate the test
function according to the chosen truncation. We will prove
\eqref{mainlocal}--\eqref{length} for the resulting form. This will
allow us to use Sections~\ref{counting} and~\ref{summation} without
any change in the weighted argument.

\subsection*{Partial sums of the annular kernels}
Suppose $\int\Omega=0$ and $\|\Omega\|_\infty\le1$. With $\psi$ as
in Section~\ref{rough}, write
\[
 r_j=2^{-j},\qquad K_j(y)=\psi(2^j|y|)\frac{\Omega(y/|y|)}{|y|^d},
 \qquad S_nf=\sum_{j\le n}K_j*f .
\]
For bounded, compactly supported $f$, the sum is finite at each
point. If $2^{-n-1}<\varepsilon\le2^{-n}$, the kernels of $S_n$
and the truncation at $\varepsilon$ differ only where
$2^{-n-1}\le|y|\le2^{-n+1}$. The difference there is bounded by
$C_d2^{nd}$. Thus
\begin{equation}\label{maxcut}
 T_\Omega^*f\le\sup_n|S_nf|+C_d Mf .
\end{equation}
The norm of $M$ on $L^2(w)$ is bounded by $C_d[w]_{A_2}$. Indeed,
the one-third trick reduces this to dyadic maximal operators.
For a finite range of scales in each grid, stopping when the average
of $|f|$ more than doubles gives a sparse averaging operator that
dominates the maximal function up to a factor of two. Apply
\eqref{usual} and then increase the range of scales.

We need two unweighted $L^2$ estimates. Write $S_n^{\Omega-\Omega_k}$
for the same partial sum with angular function $\Omega-\Omega_k$.
We claim that
\begin{equation}\label{maxdecay}
 \left\|\sup_n|S_nf|\right\|_2\lesssim_d\|f\|_2,\qquad
 \left\|\sup_n|S_n^{\Omega-\Omega_k}f|\right\|_2
                 \lesssim_d2^{-k/2}\|f\|_2 .
\end{equation}
Here the second estimate concerns the smooth annular cutoffs. This
distinction matters because the error term in \eqref{maxcut} has
no decay in $k$.

We prove the second estimate. For the first, use the multiplier
bound for $\Omega$ in Section~\ref{rough} and set $k=0$ in the
cutoff and all numerical bounds below. Put $V=T_\Omega-T_{\Omega_k}$.
Take a smooth cutoff $\chi$ equal to one on the unit ball and supported
in the ball of radius two. Let $P_n$ have multiplier
$\chi(2^{-n-k/2}\xi)$. Its kernel is a dilation of a Schwartz function.
Thus $\sup_n|P_n Vf|\lesssim M(Vf)$, and \eqref{unweighted} gives
the required bound for this term.

Write $t=2^{-n-k/2}|\xi|$. The multiplier of
$S_n^{\Omega-\Omega_k}-P_nV$ is bounded by
$C_d2^{-k/2}\min(t,t^{-1})$. Indeed, for $t\le1$ we sum the bound
$C_d2^{-k}2^{-j}|\xi|$ from Section~\ref{rough} over $j>n$.
For $t\ge2$ we sum $C_d2^j/|\xi|$ over $j\le n$. In between we use
the bound for the sum of the absolute values of all the annular
multipliers. Squaring and summing in $n$ gives a bound $C_d2^{-k}$
at each nonzero frequency. Plancherel's theorem now gives
\[
 \left\|\left(\sum_n|S_n^{\Omega-\Omega_k}f-P_nVf|^2\right)^{1/2}
          \right\|_2\lesssim_d2^{-k/2}\|f\|_2 .
\]
This proves \eqref{maxdecay}.

\subsection*{Keeping track of the chosen truncation}
Fix a finite interval $I$ of integers. For bounded, compactly
supported $f$ and $\bg=(g_n)_{n\in I}$, write
\[
 \normg=\sum_{n\in I}|g_n|,\qquad
 g^j=\sum_{\substack{n\in I\\n\ge j}}g_n.
\]
Consider the bilinear form
\begin{equation}\label{vectorform}
 \mathcal B(f,\bg)
 =\sum_{n\in I}\int g_n\sum_{\substack{j\in I\\j\le n}}K_j*f
 =\sum_{j\in I}\int g^j(K_j*f).
\end{equation}
To recover the maximum of the partial sums over $I$, choose a
maximizing index $N(x)$ measurably and put
$g_n(x)=\gamma(x)|g(x)|\ind_{\{N(x)=n\}}$, with $|\gamma|=1$
chosen to make the selected sum nonnegative after multiplication.
Then $\normg=|g|$ and \eqref{vectorform} pairs the maximum with
$|g|$. We allow arbitrary vectors since averaging may make several
components nonzero at the same point.

\subsection*{Restricting the two variables to the same set}
Assume now $\Lip(\Omega)\le2^k$ with $k\ge1$ a power of two.
Each $K_j$ is supported where $r_j/2\le|y|\le2r_j$, and
\[
 |K_j|\lesssim_d r_j^{-d},\qquad
 \Lip(K_j)\lesssim_d 2^k r_j^{-d-1}.
\]
Build the stopping family of Section~\ref{stopping} for $f$ and
$\normg$, taking $Q_0$ large enough to contain both supports and
satisfy $\ell(Q_0)>\max_{j\in I} r_j$.

For $Q\in\Spar$ define
\[
 \mathcal B_Q=\sum_{r_j<\ell(Q)}\int_Q g^{j}(K_j*f),\qquad
 A_j(Q)=Q\setminus\bigcup_{\substack{R\in\C(Q)\\\ell(R)>r_j}}R .
\]
All sums in $j$ are restricted to $I$. The strict inequality
$r_j<\ell(Q)$ guarantees $2r_j\le\ell(Q)$. Thus $x\in Q$ and
$K_j(x-y)\ne0$ imply $y\in3Q$ up to a null set. Each child $R$
takes precisely the terms with $x\in R$ and $r_j<\ell(R)$. Hence
\[
 \mathcal B_Q-\sum_{R\in\C(Q)}\mathcal B_R
 =\sum_{r_j<\ell(Q)}\int_{A_j(Q)}g^{j}(K_j*f).
\]
Summing over $Q$ recovers $\mathcal B(f,\bg)$, since only finitely
many generations can contribute. We claim that replacing the right
side by
\begin{equation}\label{symform}
 \QF(f,\bg)=\sum_{r_j<\ell(Q)}
       \int_{A_j(Q)} g^{j}\big(K_j*(f\ind_{A_j(Q)})\big)
\end{equation}
costs at most $C|Q|\av{f}{3Q}\av{\normg}{Q}$ on each cube.

\subsection*{The error from restricting the input variable}
Take $x\in A_j(Q)$ and put $r=r_j$. If $x$ belongs to a child, that
child has side at most $r$. Otherwise $x\notin O_Q$. The Whitney
construction therefore gives $\dist(x,O_Q^c)\le12r$. If $|x-y|\le2r$ and $y$ belongs to a
removed child $R$, then
\[
 4\ell(R)\le\dist(y,O_Q^c)\le14r,\qquad r<\ell(R).
\]
Since both lengths are dyadic, \emph{the only possible radius is
$r=\ell(R)/2$}. Then $x\in3R$ and \eqref{good} bounds the error from $R$ by
\[
 C|R|^{-1}\left(\int_R|f|\right)\left(\int_{3R\cap Q}\normg\right)
 \lesssim |R|\av{f}{Q}\av{\normg}{Q}.
\]
We sum this bound over the disjoint children.

If $y\in3Q\setminus Q$, the possible $x$ are within $2r$ of $\partial Q$.
The dyadic cubes $P$ of side $r$ meeting this part of $A_j(Q)$ have
total volume $O_d(r\ell(Q)^{d-1})$. For $x\in P$ we have $y\in5P$.
By \eqref{good}, the cost on $P$ is at most $C|P|\av{f}{3Q}\av{\normg}{Q}$.
Summing over $r$ proves the claim. We have obtained
\[
 \left|\mathcal B(f,\bg)-\sum_{Q\in\Spar}\QF(f,\bg)\right|
 \lesssim\sum_{Q\in\Spar}|Q|\av{f}{3Q}\av{\normg}{Q}.
\]
Estimate \eqref{usual} gives the linear weighted bound for this error.
In \eqref{symform} both variables now range over the same set, so no comparison
with a different form for the transpose will be necessary.

To obtain the estimate corresponding to \eqref{localmass}, we need
a decay estimate for the contribution of a function of integral
zero on a cube much smaller than the radius of the annulus.
We prove it next, uniformly in the number of truncations.

\subsection*{Maximal partial sums for functions supported on disjoint cubes}
We combine the angular orthogonality argument in the proof of Seeger's
lemma \cite[Lemma~2.1]{See} with the ordering of the supports used by
Lai \cite{Lai} and Wu \cite{Wu} to apply the Rademacher--Menshov
inequality. We give the details for the present kernels.

\begin{proposition}\label{disjoint}
Let $W$ run through a finite family of disjoint dyadic cubes and let
$b_W$ be supported on $W$, with integral zero and
$\|b_W\|_1\le\lambda |W|$. Fix an integer $s\ge0$ and put
$j_W=j(W)-s$. For $H_j=K_j$ or $H_j=K_j(-\,\cdot\,)$ we have
\begin{equation}\label{maxbad}
 \left\|\sup_n\left|\sum_{j_W\le n} H_{j_W}*b_W\right|\right\|_2
 \lesssim_d (1+s)2^{-s/2}\lambda\left(\sum_W |W|\right)^{1/2}.
\end{equation}
This estimate uses only the normalization $\|\Omega\|_\infty\le1$.
\end{proposition}

\begin{proof}
Put $\delta=2^{-s}$ and $r_W=2^{-j_W}$, so $\ell(W)=\delta r_W$.
We first prove for every subfamily $\mathcal A$ that
\begin{equation}\label{anysum}
 \left\|\sum_{W\in\mathcal A}H_{j_W}*b_W\right\|_2^2
 \lesssim_d \delta\lambda^2\sum_{W\in\mathcal A}|W|.
\end{equation}
Write $b_W=\operatorname{div}\mu_W$ for a vector measure supported
on the closure of $W$ with total variation at most
$C_d\ell(W)\|b_W\|_1$. Indeed, in $\int b_W\phi$ subtract the value
of $\phi$ at the center $x_W$ of $W$ and integrate its gradient
along the segments from the center. More explicitly, we define
$\mu_W$ by
\[
 \int F\cdot d\mu_W
 =-\int_W b_W(y)\int_0^1 F(x_W+t(y-x_W))\cdot (y-x_W)\,dt\,dy
\]
for continuous vector fields $F$. Testing against $\nabla\phi$ gives
the stated identity with the distributional sign convention.

Take a maximal $\delta$-separated set of directions $e_\nu$ and
partition the sphere into measurable pieces lying within distance
$\delta$ of the corresponding directions. Write $H_{j,\nu}$ for the
parts of $H_j$ and put $\theta=y/|y|$. In distributions,
\[
 \partial_{e_\nu}H_{j,\nu}
 =\operatorname{div}\big((e_\nu-\theta)H_{j,\nu}\big)+R_{j,\nu},
 \qquad R_{j,\nu}=\operatorname{div}(\theta H_{j,\nu}).
\]
Integration by parts in the radial variable gives
$|H_{j,\nu}|+r|R_{j,\nu}|\lesssim_d r^{-d}$ for $r=2^{-j}$.
In fact, in polar coordinates $R_{j,\nu}$ is
$t^{1-d}\partial_t(t^{d-1}H_{j,\nu}(t\theta))$, where $t=|y|$.
The radial derivative leaves the angular cutoff unchanged, even
though that cutoff is only measurable. Both kernels are supported in a tube of length $O(r)$ and radius
$O(\delta r)$ parallel to $e_\nu$.

Sum over $W\in\mathcal A$, writing $j=j_W$ in each summand, and set
\[
 F_\nu=\sum_W H_{j,\nu}*b_W,\qquad
 G_\nu=\sum_W\big(((e_\nu-\theta)H_{j,\nu})*b_W
                              +R_{j,\nu}*\mu_W\big).
\]
Then $\partial_{e_\nu}F_\nu=\operatorname{div}G_\nu$. For a centered
box $U_{W,\nu}$ of length $C_d r_W$ and transverse sides
$C_d\delta r_W$ in these coordinates we have
\[
 |F_\nu|+\delta^{-1}|G_\nu|
 \lesssim_d \lambda\sum_{W\in\mathcal A}
               r_W^{-d}\ind_{U_{W,\nu}}*\ind_W .
\]
Indeed, if a summand contributes at $x$, the enlarged box $x-U_{W,\nu}$
contains $W$. Here we used $|e_\nu-\theta|\le\delta$ and
$\|\mu_W\|\lesssim_d\delta r_W\lambda |W|$.

For fixed $\nu$ these boxes are dilates of one box. Their maximal
averages have a uniform $L^2$ bound by a linear change of variables.
Pair the last sum with a test function and bound its box average on
each $W$ by this maximal function. Disjointness gives
\[
 \|F_\nu\|_2+\delta^{-1}\|G_\nu\|_2
 \lesssim_d \lambda\delta^{d-1}
             \left(\sum_{W\in\mathcal A}|W|\right)^{1/2}.
\]
For a unit vector $\omega$, at most $C_d t\delta^{1-d}$ directions
satisfy $|e_\nu\cdot\omega|\le t$ for $t\ge\delta$, by packing disjoint
caps of radius $\delta/3$ in the enlarged strip. Summing over dyadic
$t$ starting at $\delta$ gives
\[
 \sum_\nu(1+\delta^{-2}|e_\nu\cdot\omega|^2)^{-1}
 \lesssim_d\delta^{2-d}.
\]
For $\omega=\xi/|\xi|$ we have
$(e_\nu\cdot\omega)\widehat F_\nu(\xi)=\omega\cdot\widehat G_\nu(\xi)$.
Cauchy--Schwarz with the preceding weights and Plancherel now give
\[
 \left\|\sum_\nu F_\nu\right\|_2^2
 \lesssim_d \delta^{2-d}\sum_\nu
       \big(\|F_\nu\|_2^2+\delta^{-2}\|G_\nu\|_2^2\big)
 \lesssim_d\delta\lambda^2\sum_{W\in\mathcal A}|W|,
\]
since there are $O_d(\delta^{1-d})$ directions. This proves \eqref{anysum}.

To pass to partial sums we count only the scales which can contribute
at a given point. By the one-third trick choose a cube $P_W$ of side
$16r_W$ in one of a fixed number of dyadic grids containing
$W+[-2r_W,2r_W]^d$. This set has side at most $5r_W$ and contains
the support of $H_{j_W}*b_W$. The side length $16r_W$ can be prescribed here because $5r_W<16r_W/3$.
At this scale the three possible boundary positions in each
coordinate are spaced $16r_W/3$ apart. Thus one can avoid the
given set in each coordinate. The grids with the usual alternating
one-third shifts give these choices at every dyadic scale.

Work in one grid at a time. For each distinct $P=P_W$ let $q(P)$
be the number of distinct such cubes containing $P$, including
itself. Write $q_W=q(P_W)$. Counting ancestors in this grid gives
\begin{equation}\label{rank}
 \sum_W q_W|W|
 =\sum_P\sum_{W:\,P_W\subseteq P}|W|
 \le\sum_P |P|\lesssim_d 2^{ds}\sum_W |W|.
\end{equation}
At each $x$ the cubes $P$ containing $x$ form a chain. Along this
chain $j_W$ and $q_W$ increase in the same order, with equal indices
for equal cubes. Thus every partial sum at $x$ is a partial sum in
the order of $q_W$. More explicitly, at a given $x$ discard the
terms for which $x\notin P_W$, since they vanish there. Among the
remaining terms $j_W\le n$ selects an initial segment of the
distinct $q_W$ values, taking all terms of each selected value.
The last value may depend on $x$, which is harmless under the
supremum.

On an interval of $2^m$ consecutive values of $q_W$ the $L^2$ norm
of the maximal partial sum starting at its left endpoint is at most
\[
 C_d(m+1)\delta^{1/2}\lambda
 \left(\sum_{W:\,q_W\ \text{in the interval}}|W|\right)^{1/2}.
\]
Indeed each initial segment is a disjoint union of at most one dyadic
subinterval at each of the $m+1$ lengths. At each length bound the
maximum by the square root of the sum of squares and apply
\eqref{anysum} to the disjoint groups of cubes. This is the
Rademacher--Menshov argument.

Use first the interval $1\le q_W\le 2^{ds}$ and then the intervals
$2^{ds+i}<q_W\le2^{ds+i+1}$, $i\ge0$. By \eqref{rank} the sum of
$|W|$ in each latter interval is at most $C_d2^{-i}\sum_W|W|$.
Summing the bounds costs $O_d(1+s)$ since
$\sum_{i\ge0}(1+ds+i)2^{-i/2}\lesssim_d 1+s$. Adding the estimates
for the finitely many grids proves \eqref{maxbad}.
\end{proof}

\subsection*{A local estimate for a function of integral zero on each child}
We now use Proposition~\ref{disjoint} to obtain the analogue of
\eqref{localmass}. Fix $Q$ and keep its children fixed. Let $b$ and
$h$ denote the two inputs of \eqref{symform}, one scalar and one
vector. The scalar function always occupies the first slot.
The absolute value of a vector is its pointwise $\ell^1$ norm.

Suppose $b$ is supported on the union of the children, with
\[
 \int_R b=0,\qquad \int_R|b|\lesssim_d |R|
 \qquad (R\in\C(Q)).
\]
For a vector the first identity holds componentwise. Suppose $h$
is supported in $Q$, with $\av{h}{R}\lesssim_d1$ on every child
and $|h|\lesssim_d1$ off the children. For $l\ge1$ and $0<\rho\le2$
assume
\[
 \|h\|_1\le\rho|Q|,\qquad \|h\|_\infty\le C_d^{2l+2}
\]
with the fixed dimensional constant of Section~\ref{pieces}.
We claim that
\begin{equation}\label{localmax}
 \begin{cases}
 |\QF(b,h)| &\text{if }b\text{ is scalar},\\
 |\QF(h,b)| &\text{if }b\text{ is a vector}
 \end{cases}
 \ \lesssim_d l|Q|\rho^{3/4}.
\end{equation}

\medskip
\noindent\emph{The estimate using the integral of $h$.}

Split $b$ over the children. For the part on $R$, only radii
$r_j\ge\ell(R)$ occur in \eqref{symform}. Group the terms by the integer
$s\ge0$ determined by $r_j=2^s\ell(R)$. This grouping is legitimate since $I$ is finite, each $K_j$ is
bounded and the restrictions of $b$ to the children have summable
$L^1$ norms. For fixed $s$ each $R$
occurs at most once. The size of the kernel bounds the contribution
for this $s$ by
\[
 C\sum_R |R|\av{h}{P_R},\qquad
 P_R\text{ concentric with }R,\quad \ell(P_R)=8\cdot2^s\ell(R).
\]
Indeed, $P_R$ contains all possible points paired with $R$. Every
child meeting $P_R$ has side at most $C\ell(P_R)$, by the distance
bounds for $O_Q^c$ at the center of $R$ and on that child. Thus all
such children lie in a fixed enlargement of $P_R$. Disjointness
and the hypotheses on $h$ give $\av{h}{P_R}\lesssim1$. As
$R\subset P_R$, the sum is at most
\[
 C\int_Q\min(1,Mh)\le C\int_Q(Mh)^{7/8}
 \lesssim |Q|\rho^{7/8}
\]
by weak type $(1,1)$, with $Mh=M(|h|)$. For the last step,
integrate the distribution function using the bound
$\min(|Q|,C_d\|h\|_1/t)$ at height $t$.

\medskip
\noindent\emph{The estimate using cancellation.}
For $s\ge2$ the restriction in the other variable disappears within
$Q$. Indeed, if $x\in R$, $y\in Q$, and $|x-y|\le2r_j$, then
\[
 \dist(y,O_Q^c)\le12\ell(R)+2r_j\le 5r_j<8r_j.
\]
Every removed child has side at least $2r_j$ and hence distance at least $8r_j$ from $O_Q^c$.
We may therefore use the full convolution, since $h$ vanishes
outside $Q$.

Write $j_R=-\log_2\ell(R)-s$, retaining only $j_R\in I$ with
$r_{j_R}<\ell(Q)$. There are finitely many eligible $R$
because $I$ is finite. For scalar $b$, expand the sum $h^{j_R}=\sum_{n\ge j_R}h_n$ and
sum in $R$ first. The absolute value of the contribution is at most
\[
 \int_Q |h(x)|\sup_n\left|
    \sum_{R:\,j_R\le n}K_{j_R}*(b\ind_R)(x)\right|\,dx .
\]
For vector $b$, interchange the two integrations. The corresponding bound is
\[
 \int_Q |h(y)|\left|\sum_R\left[K_{j_R}(-\,\cdot\,)*
       \left(\ind_R\sum_{n\in I,\,n\ge j_R}b_n\right)\right](y)\right|\,dy .
\]
In the second display each scalar input on $R$ has mean zero and
$L^1$ norm $O(|R|)$. Proposition~\ref{disjoint} gives an $L^2$ bound
$C(1+s)2^{-s/2}(\sum_R|R|)^{1/2}$ in the first case and also in the
second, by using the reflected kernel and the complete sum.
In both cases Cauchy--Schwarz bounds the contribution by
\[
 C(1+s)2^{-s/2}|Q|^{1/2}\|h\|_2
 \le C_d^{2l+5}(1+s)2^{-s/2}|Q|.
\]
For $s\le C_0l$ sum the first bound. Choose $C_0$ so large that
for larger $s$ the second bound is at most $C2^{-s/4}|Q|$.
Taking the powers $6/7$ and $1/7$ of the two bounds gives
$C2^{-s/28}|Q|\rho^{3/4}$. Summation proves \eqref{localmax}.

\subsection*{Reduction to the two estimates of Section~\ref{pieces}}
Fix $Q$ and normalize $\av{f}{Q}=\av{\normg}{Q}=1$ without
changing the stopping family. If either average is zero, the form
\eqref{symform} vanishes. Define $f_l,\bg_l$ by the averaging formula
in Section~\ref{pieces}, component by component for $\bg$. In
particular $f_1,\bg_1$ are obtained by averaging on the children.
Put
\[
 b_f=f\ind_Q-f_1,\qquad b_{\bg}=\bg\ind_Q-\bg_1 .
\]
Both differences satisfy the assumptions on $b$ in \eqref{localmax}.
We claim that
\[
 |\QF(f,\bg)-\QF(b_f,b_{\bg})|\lesssim_d |Q|.
\]
Indeed, $f_1$ and $\bg_1$ are bounded by a dimensional constant and
their $L^1$ norms are at most $|Q|$. Thus \eqref{localmax} with
$l=\rho=1$ bounds the two terms containing one difference and one
average.

For the term $\QF(f_1,\bg_1)$ remove the restriction to $A_j(Q)$
on the input $f_1$. This costs $O_d(|Q|)$ by the same estimate as
for \eqref{symform}, since both inputs are bounded and vanish outside
$Q$. For fixed $x\in Q$ and $n\in I$ the indices $j\in I$ satisfying
$r_j<\ell(Q)$, $x\in A_j(Q)$ and $j\le n$ form an interval, possibly
empty. The absolute value of the sum over this interval is at most
$2\sup_m|S_m f_1(x)|$. By \eqref{maxdecay} and Cauchy--Schwarz the
remaining pairing is at most
$C_d\|f_1\|_2\||\bg_1|\|_2\lesssim_d |Q|$. This proves the claim.

We now keep $b_f$ fixed and decompose the other difference as
\[
 b_{\bg}=\sum_{l=1,2,4,\ldots,k}J_l\bg+(\bg\ind_Q-\bg_{2k}),
 \qquad J_l\bg=\bg_{2l}-\bg_l .
\]
Here the bold subscripted function $\bg_l$ denotes the vector of
averages at stopping depth $l$, whereas $g_n$ denotes a component
of the original vector. Put $d\mu=\normg\,dx$ and, with $E_{Q,l}$
as in Section~\ref{pieces}, set
\[
 c_{Q,l}=|\QF(b_f,(J_l\bg)\ind_{E_{Q,l}})|.
\]
For $W\in\C_l(Q)$ we have
\[
 \int_W (J_l\bg)_n=0\quad(n\in I),\qquad
 \int_W|J_l\bg|\le2\mu(W).
\]
Thus $h=(J_l\bg)\ind_{E_{Q,l}}$ satisfies
$\int_R|h|\le2\mu(R)\lesssim_d |R|$ on the children and vanishes
elsewhere. Also $\|h\|_\infty\le C_d^{2l+2}$ and
$\|h\|_1\le2\mu(E_{Q,l})$. Applying \eqref{localmax} with
$\rho=2\mu(E_{Q,l})/|Q|$ proves \eqref{mass}, since $\mu(Q)=|Q|$.
If $\rho=0$ the pairing is zero.

For \eqref{length} let $R$ be the child of $Q$ containing $W$.
Each $A_j(Q)$ contains all of $R$ or is disjoint from it. On a
contributing annulus the sum of the components with $n\ge j$ has
integral zero on $W$. The set of integration in the other variable
is independent of the point of $W$. We can therefore subtract the
kernel at the center of $W$, as in Section~\ref{pieces}. This gives
\[
 |\QF(b_f,(J_l\bg)\ind_W)|
 \lesssim_d \mu(W)
 \sum_{\ell(R)\le r_j<\ell(Q)}\min\{1,2^k\ell(W)/r_j\}.
\]
Indeed, the size and Lipschitz bounds for $K_j$ give the indicated
minimum times $C_dr_j^{-d}$. The integral of $|b_f|$ on the cube of
side $8r_j$ centered at the center of $W$ is $O_d(r_j^d)$ by
\eqref{good} and the bound on $f_1$.

The sum is at most $C_d\min(k,j(R)-j(Q))$, since the terms with
$r_j>2^k\ell(W)$ form a geometric series. Summing over retained
cubes proves \eqref{length}. On a discarded cube the sum is
$O_d(2^{-k})$. The same bound holds for the remainder at depth
$2k$, since then $\ell(W)\le2^{1-2k}\ell(R)$. Consequently
\[
 |\QF(f,\bg)|\lesssim_d |Q|+\sum_l c_{Q,l}.
\]
To decompose $f$ instead, keep $b_{\bg}$ fixed and use
$c_{Q,l}=|\QF((J_lf)\ind_{E_{Q,l}},b_{\bg})|$ and $d\mu=|f|\,dx$.
The second case of \eqref{localmax} gives \eqref{mass}. Now $J_lf$
has integral zero on $W$, and the sum of the components of
$b_{\bg}$ with $n\ge j$ is bounded in absolute value by $|b_{\bg}|$.
The same annular estimate therefore gives \eqref{length}.

For the decomposition of $\bg$, undo the normalization by
multiplying each $c_{Q,l}$ by the original $\av{\normg}{Q}$.
Both right sides in \eqref{mass} and \eqref{length} are homogeneous
of degree one in $\mu$, and the remaining factor in
\eqref{mainlocal} is $\av{f}{Q}$. For the decomposition of $f$
the factors are interchanged. Thus Sections~\ref{counting}
and~\ref{summation} apply with $\normg$ in place of $|g|$ in the
weighted averages. Adding the error from \eqref{symform}, we obtain
\begin{equation}\label{smoothpartial}
 |\mathcal B(f,\bg)|\lesssim_d
 \sqrt{k}\,[w]_{A_2}\|f\|_{L^2(w)}\|\normg\|_{L^2(\sigma)} .
\end{equation}

\subsection*{Passage to maximal truncations}
For a measurable choice $N(x)\in I$ write
\[
 L_N^\Omega f(x)=\sum_{\substack{j\in I\\ j\le N(x)}}K_j*f(x).
\]
The dependence on $I$ is understood. By the choice of components
after \eqref{vectorform} and duality, \eqref{smoothpartial} gives
\begin{equation}\label{smoothLN}
 \|L_N^\Omega\|_{L^2(w)\to L^2(w)}
 \lesssim_d\sqrt{k}\,[w]_{A_2}
\end{equation}
uniformly in $I,N$, whenever $\|\Omega\|_\infty\le1$ and
$\Lip(\Omega)\le2^k$. Increasing $k$ to the next power of two
extends this estimate to every integer $k\ge1$.

To pass from this estimate to $T_\Omega^*$, choose $I=[-m,m]\cap
\mathbb Z$ and let $N(x)$ be a maximizing index. For bounded,
compactly supported $f$ and fixed $x,n$, the sum ending at $n$
eventually equals $S_nf(x)$. Thus the lower limit of the maxima
dominates $\sup_n|S_nf(x)|$. By Fatou's lemma and \eqref{maxcut},
any bound uniform in $I,N$ for $L_N^\Omega$ gives the same bound
for $T_\Omega^*$ up to an additive $C_d[w]_{A_2}\|\Omega\|_\infty$.

For completeness, every truncation at positive radius is absolutely
convergent on $L^2(w)$. Indeed, for the cube $Q$ of side
$2\varepsilon$ centered at $x$, summation over $Q$ and the annuli
$2^{i+1}Q\setminus2^iQ$ gives
\[
 \int_{|x-y|>\varepsilon}\frac{\sigma(y)}{|x-y|^{2d}}\,dy
 \lesssim_d [w]_{A_2}\sum_{i\ge0}\frac1{w(2^iQ)}<\infty .
\]
The series converges because Cauchy--Schwarz and the $A_2$
condition give $w(2Q\setminus Q)\ge w(2Q)/(4[w]_{A_2})$.
Another application of Cauchy--Schwarz proves pointwise convergence
of each truncation under approximation in $L^2(w)$. Taking the
supremum and applying Fatou's lemma extends the estimate by density.

\subsection*{The angular approximation for maximal truncations}
We can now use the argument of Section~\ref{rough}. For continuous
$\Omega$ of mean zero, apply \eqref{smoothLN} and the preceding
passage to maximal truncations to the normalized angular differences
$\Phi_k=\Omega_{2k}-\Omega_k$. When $\omega_\Omega(2^{-k})>0$, the
normalizing factor is $C_d\omega_\Omega(2^{-k})$ and the Lipschitz
index is $2k$. Zero differences can be omitted. It follows that
\[
 \|T_{\Phi_k}^*\|_{L^2(w)\to L^2(w)}
 \lesssim_d [w]_{A_2}\sqrt{k}\,\omega_\Omega(2^{-k}).
\]
For the initial term the bound is $C_d[w]_{A_2}\|\Omega\|_\infty$.
By subadditivity the bounds sum as in the proof of \eqref{modulus}.
At every fixed radius the truncated integrals converge by uniform
convergence of the angular functions and absolute integrability.
Taking the lower limit gives
\begin{equation}\label{maxmodulus}
 \|T_\Omega^*\|_{L^2(w)\to L^2(w)}
 \lesssim_d [w]_{A_2}
     \int_0^1\frac{\omega_\Omega(u)}{\sqrt{\log(e/u)}}\,\frac{du}{u}.
\end{equation}
The argument following \eqref{modulus} proves the upper bound
in Theorem~\ref{maximal}\textup{(i)}.

For part~\textup{(ii)} assume only $\|\Omega\|_\infty\le1$ and
mean zero. We interpolate before taking the maximum. For fixed
$I,N$ the operator $L_N^\Omega$ is linear in $f$ and depends linearly
on the angular function. Since a sum over an interval is a difference
of two partial sums, applying \eqref{maxdecay} to the errors at $k$
and $2k$ gives
\[
 \|L_N^{\Phi_k}\|_{L^2\to L^2}\lesssim_d 2^{-k/2}.
\]
Also $\|\Phi_k\|_\infty\le2$ and $\Lip(\Phi_k)\le C_d2^{2k}$, so
\eqref{smoothLN} gives
$\|L_N^{\Phi_k}\|_{L^2(v)\to L^2(v)}\lesssim_d\sqrt{k}\,[v]_{A_2}$
for every $v\in A_2$. Taking $v=w^{1+\varepsilon}$ with
$\varepsilon=c_d/[w]_{A_2}$ and interpolating as in
Section~\ref{rough}, we obtain
\[
 \|L_N^{\Phi_k}\|_{L^2(w)\to L^2(w)}
 \lesssim_d [w]_{A_2}\sqrt{k}\,2^{-c_d' k/[w]_{A_2}} .
\]
Summing over $k=1,2,4,\ldots$ and adding the initial term
$L_N^{\Omega_1}$ gives $C_d[w]_{A_2}^{3/2}$ uniformly in $I,N$.
Indeed, the angular approximations converge to the selected sum in
unweighted $L^2$ on bounded, compactly supported inputs by
\eqref{maxdecay}, so we can use Fatou's lemma along a subsequence.
The passage to maximal truncations and homogeneity now give
Theorem~\ref{maximal}\textup{(ii)}. The same bounds hold for the
supremum over all annuli $\varepsilon<|y|<R$, since the integral over
an annulus is the difference of two truncations.

\section{Sharpness of the weighted and sparse bounds}\label{sharpness}

We use a variant of Honz\'ik's construction \cite{H}. One angular function and one sequence of pairs of test functions
will give the lower bounds for the rough operator, its maximal
truncation and the sparse constants. By smoothing this same angular
function we obtain the examples for part~\textup{(i)} of both
theorems. We first record the precise assertion about sparse
domination.

For $1\le p,q\le3/2$ let $C_{p,q}(T)$ be the least constant in
\[
 |\langle Tf,g\rangle|\le C_{p,q}(T)
   \sup_{\Spar}\sum_{Q\in\Spar}|Q|\avp{f}{Q}{p}\avp{g}{Q}{q}
\]
for bounded, compactly supported $f,g$. We denote the supremum on the right by $\Lambda_{p,q}(f,g)$.
We use the same sparseness parameter as in \eqref{known}, taken
at most $1/2$. The lower estimates below work for
any fixed positive sparseness parameter.

\begin{proposition}\label{lower}
For each $d\ge2$ there is a real, even function $\Omega$ of mean
zero on $\mathbb S^{d-1}$, with $\|\Omega\|_\infty=1$, such that
\[
 C_{p,q}(T_\Omega)\simeq_d \min(p',q')
 \qquad (1\le p,q\le3/2,\ (p,q)\ne(1,1)),
\]
where $1'=\infty$. In particular $C_{1,q}(T_\Omega)\simeq_d q'$
as $q\downarrow1$, and $C_{1,1}(T_\Omega)=\infty$. For this same
$\Omega$ there are weights $w_m$ with $[w_m]_{A_2}\simeq_d m$ and
\[
 \|T_\Omega\|_{L^2(w_m)\to L^2(w_m)}\gtrsim_d m^{3/2}.
\]
\end{proposition}

\begin{proof}
The upper bound for $C_{p,q}$ follows from \eqref{known} and its
transpose, since normalized averages increase with their exponent.
We turn to the construction.

\subsection*{The directions of the kernel}
Let $z_0=(1/2,\ldots,1/2)$. For each sufficiently large integer $m$
put $N=2^m$ and let $O_m$ be the union of the spherical caps of angular
radius $N^{-4}$ centered at the directions
\[
 \frac{\xi}{|\xi|},\qquad \xi\in z_0+\mathbb Z^d,\quad |\xi|\le 2\sqrt d\,N .
\]
There are at most $C_d N^d$ such caps, each of surface measure at
most $C_d N^{-4(d-1)}$. Since $d-4(d-1)<0$, we can choose $m_0$
so that $O=\bigcup_{m\ge m_0}O_m$ has less than half the surface
measure of the sphere. Fix
\[
 \Omega=\ind_O-\frac{|O|}{|\mathbb S^{d-1}\setminus O|}
                        \ind_{\mathbb S^{d-1}\setminus O}.
\]
This function has mean zero and supremum norm one. It is even
because $z_0+\mathbb Z^d$ is invariant under reflection in the origin.
Taking the union over $m$ allows us to keep $\Omega$ fixed.

\subsection*{The common test functions}
For $m\ge m_0$ set
\[
 \Gamma=\{1,\ldots,N\}^d,\qquad \epsilon=\frac1m,\qquad
 \tau=N^{-6},\qquad
 \varphi_m(z)=\frac1m |z|^{-d+\epsilon}\ind_{\{\tau^2<|z|<\tau\}} .
\]
We place a copy of $\varphi_m$ at each point of two translated
lattices by setting
\[
 f_m(y)=\sum_{i\in\Gamma}\varphi_m(y-i),\qquad
 g_m(x)=\sum_{j\in\Gamma}\varphi_m(x-j-z_0).
\]
The functions are bounded and the individual supports are disjoint.
The mass of each copy is independent of $m$, since
\[
 \int\varphi_m(z)\,dz=
 |\mathbb S^{d-1}|\frac{\tau^\epsilon-\tau^{2\epsilon}}{m\epsilon}
 =|\mathbb S^{d-1}|(2^{-6}-2^{-12}).
\]

If $x\in B(j+z_0,\tau)$ and $y\in B(i,\tau)$, the vector $x-y$
differs from $j+z_0-i$ by at most $2\tau$ and $|j+z_0-i|\ge1/2$.
The angular difference is at most $C\tau<N^{-4}$ for $m_0$
sufficiently large. Thus the kernel has positive sign on every
pair of these balls and
\[
 T_\Omega f_m(x)\gtrsim \sum_{i\in\Gamma}|j+z_0-i|^{-d}
 \gtrsim m
\]
whenever all the coordinates of $j$ are between $N/4$ and $3N/4$.
Indeed, for $1\le l<N/4$ there are at least $c_d l^{d-1}$ points
with $|j-i|_\infty=l$, each at distance at most $C_d l$ from $j+z_0$.
Summing $1/l$ gives the last inequality. Integrating against $g_m$
on the corresponding balls, and using positivity on the others, gives
\begin{equation}\label{lattice}
 \langle T_\Omega f_m,g_m\rangle\gtrsim m N^d .
\end{equation}

\subsection*{The sparse lower bound}
Every cube $Q$ giving a nonzero summand must meet both supports.
In particular $\ell(Q)\ge 1/4$. For $h=f_m,g_m$ we have
\[
 \int_Q h\lesssim\min(|Q|,N^d),\qquad
 \|h\|_\infty\le 2^{12dm}.
\]
Indeed, $Q$ meets at most $C_d\min(|Q|,N^d)$ copies, and each
copy has bounded mass. The supremum bound follows from
$|z|\ge\tau^2$ on the support of $\varphi_m$. Applying
$\avp{h}{Q}{p}\le\|h\|_\infty^{1/p'}\av{h}{Q}^{1/p}$ to the first
function and the analogous inequality with exponent $q$ to the
second gives
\[
 \avp{f_m}{Q}{p}\avp{g_m}{Q}{q}
 \lesssim 2^{12dm(1/p'+1/q')}
       \min(1,N^d/|Q|)^{1/p+1/q}.
\]

For every sparse family the contributing cubes of side at most
$N$ lie in a common cube of side $C_d N$, so their volumes sum to
at most $C_d N^d$. For $l\ge0$, those with
$2^l N<\ell(Q)\le2^{l+1}N$ lie in a cube of side $C_d2^l N$.
Their volumes sum to at most $C_d 2^{ld}N^d$. The factor
$(N^d/|Q|)^{1/p+1/q}$ makes the resulting series geometric, uniformly
in $p,q$, since $1/p+1/q\ge4/3$. Thus \eqref{lattice} gives
\[
 C_{p,q}(T_\Omega)\gtrsim m\,2^{-12dm(1/p'+1/q')}.
\]
If $(p,q)\ne(1,1)$ take $m=m_0+\lceil\min(p',q')\rceil$. The
exponential factor is then bounded below by a positive dimensional
constant. If $p=q=1$ let $m$ tend to infinity.

\subsection*{The weighted lower bound}
Put $R=1/8$, $r=R m^{-1/d}$ and
\[
 v_a(z)=\max\{1,(a/|z|)^{d-\epsilon}\},\qquad
 w_m(x)=\prod_{i\in\Gamma}v_R(x-i)^{-1}v_r(x-i-z_0).
\]
The balls on which these factors differ from one are disjoint.
The smaller radius on the translated lattice ensures that each
of its balls has bounded $w_m$-mass. Write $\sigma_m=1/w_m$.

We verify $[w_m]_{A_2}\simeq m$. First,
$[|x|^{-d+\epsilon}]_{A_2}\lesssim 1/\epsilon$. On cubes at distance
greater than their diameter from the origin the power is comparable
to a constant. Every other cube of side length $l$ is contained in
$B(0,2\sqrt d\,l)$. Integration on this ball bounds the averages
of the power and its reciprocal by $C_d l^{-d+\epsilon}/\epsilon$
and $C_d l^{d-\epsilon}$, respectively. The same characteristic
bound holds for $v_a$ and its reciprocal because
$[\max(1,\omega)]_{A_2}\le1+[\omega]_{A_2}$.

Any cube of diameter less than $1/4$ meets at most one modified
ball. A larger cube $Q$ meets at most $C_d|Q|$ balls. Since
\[
 \int_{B(0,a)}v_a(z)\,dz=|\mathbb S^{d-1}|a^d/\epsilon,
\]
we get $(w_m)_Q\lesssim1$ and $(\sigma_m)_Q\lesssim m$ on
the larger cubes. For the reverse inequality use a cube of fixed
side $2R$ centered at an unshifted lattice point. The average of
$w_m$ is bounded below by a dimensional constant, and the integral
of $\sigma_m$ on the inscribed ball is comparable to $m$.

We have $\tau<r$ for all sufficiently large $m$. On the unshifted
annuli $w_m(i+z)=(|z|/R)^{d-\epsilon}$, while on the shifted
annuli $\sigma_m(i+z_0+z)=(|z|/r)^{d-\epsilon}$. For $a=R,r$ we have
\[
 \int \varphi_m(z)^2(|z|/a)^{d-\epsilon}\,dz
 =\frac{a^{-d+\epsilon}}m\int\varphi_m(z)\,dz .
\]
It follows that
$\|f_m\|_{L^2(w_m)}^2\simeq N^d/m$ and
$\|g_m\|_{L^2(\sigma_m)}^2\simeq N^d$, since
$r^{-d+\epsilon}\simeq m$. Applying \eqref{lattice} once more,
we conclude that
\[
 \|T_\Omega\|_{L^2(w_m)\to L^2(w_m)}
 \ge\frac{|\langle T_\Omega f_m,g_m\rangle|}
          {\|f_m\|_{L^2(w_m)}\|g_m\|_{L^2(\sigma_m)}}
 \gtrsim m^{3/2}.
\]
This also proves the sharpness assertion in Theorem~\ref{main}\textup{(ii)}.
\end{proof}

\subsection*{Sharpness of the estimate for smooth angular functions}
The preceding construction also explains why the square root in
Theorem~\ref{main}\textup{(i)} cannot be improved. Recall that for each $m$ we
used caps of angular radius $N^{-4}$, but all the directions tested
by $f_m$ and $g_m$ are within $C N^{-6}$ of the centers of these
caps. We can therefore smooth $\Omega$ without changing the pairing
in \eqref{lattice}.

Indeed, let $\Omega_{5m}$ be the average constructed in
Section~\ref{rough}. Its averaging kernel is supported where
$|\theta-\theta'|\le 2^{-5m}=N^{-5}$. The corresponding angular
distance is at most $C N^{-5}$. For $m$ sufficiently large,
$C N^{-6}+C N^{-5}<N^{-4}$. Thus for $x\in\operatorname{supp}g_m$
and $y\in\operatorname{supp}f_m$ the entire average at
$(x-y)/|x-y|$ is taken inside a cap on which $\Omega=1$. It follows
that
\[
 \langle T_{\Omega_{5m}}f_m,g_m\rangle
 =\langle T_\Omega f_m,g_m\rangle,\qquad
 \frac{\|T_{\Omega_{5m}}\|_{L^2(w_m)\to L^2(w_m)}}{[w_m]_{A_2}}
 \gtrsim_d \sqrt{m}.
\]
The angular function $\Omega_{5m}$ is smooth, has mean zero and
satisfies $\|\Omega_{5m}\|_\infty\le1$ and
$\Lip(\Omega_{5m})\le C_d 2^{5m}$. For every sufficiently large
integer $k$, take $m=\lfloor k/6\rfloor$. Then
$C_d 2^{5m}\le 2^k$ and $\sqrt{m}\simeq\sqrt{k}$. This proves
the optimality of $\sqrt{k}$ in \eqref{smoothbound}.

The same smooth kernels explain why an ordinary sparse bound
with two $L^1$ averages cannot yield the factor $\sqrt{k}$.
Indeed, the sparse sum for $f_m,g_m$ with $p=q=1$ was bounded
above by $C_dN^d$, whereas smoothing preserves the lower bound
$c_d mN^d$ in \eqref{lattice}. Hence
$C_{1,1}(T_{\Omega_{5m}})\gtrsim_d m\simeq k$. The reverse
estimate follows from the Dini sparse bound
\cite[Theorem~3.1]{NYJM} and the bound for the Dini integral below.

We next verify sharpness for the \emph{actual} Dini integral of
$\Omega_{5m}$. The function equals one on the directions tested above,
so $\|\Omega_{5m}\|_\infty=1$. Its Lipschitz bound implies
\[
 \|\omega_{\Omega_{5m}}\|_{\mathrm{Dini}}
 \le\int_0^1\min\{2,C_d 2^{5m}u\}\,\frac{du}{u}\lesssim_d m.
\]
The reverse inequality follows from \eqref{dinibound} and the lower
bound of order $\sqrt{m}$ for the ratio of the norm to $[w_m]_{A_2}$.
Thus $\|\omega_{\Omega_{5m}}\|_{\mathrm{Dini}}\simeq_d m$.
This proves the sharpness assertion in Theorem~\ref{main}\textup{(i)}.

The same examples prove both sharpness assertions in
Theorem~\ref{maximal}. Indeed, the supports of $f_m$ and $g_m$ are
at distance greater than $1/4$. On the support of $g_m$ the
truncation at $1/4$ therefore gives exactly the original integral
against $f_m$, both for the fixed rough function $\Omega$ and for
$\Omega_{5m}$. Since $g_m\ge0$, the pairing with the maximal
truncation dominates the absolute value of the original pairing.

Finally, the power $1/2$ in the denominator of \eqref{modulus} and
\eqref{maxmodulus} cannot be increased. For $1/2<\gamma<1$, splitting
the integral at $2^{-5m}$ gives
\[
 \int_0^1\frac{\omega_{\Omega_{5m}}(u)}{(\log(e/u))^\gamma}
                 \,\frac{du}{u}
 \lesssim_{d,\gamma} 1+m^{1-\gamma}=o(\sqrt{m}).
\]
This contradicts the lower bounds if $\gamma$ replaces $1/2$.
Larger values of $\gamma$ give still smaller integrals.

\subsection*{What can be obtained by optimizing the sparse bound?}
We now make the observation in the introduction precise.
For the same $\Omega$ and $w_m$ as in Proposition~\ref{lower}, there
are bounded, compactly supported functions $u,v$ for which
\[
 \inf_{\substack{1\le p,q\le3/2\\(p,q)\ne(1,1)}}
 C_{p,q}(T_\Omega)\Lambda_{p,q}(u,v)
 \gtrsim [w_m]_{A_2}^2\|u\|_{L^2(w_m)}\|v\|_{L^2(\sigma_m)} .
\]
The reverse inequality holds for all inputs. Indeed, take
$\rho=1+c_d/[w_m]_{A_2}$ with $c_d$ sufficiently small. Choose
$(p,q)=(1,\rho)$ in the infimum, use
$C_{1,\rho}(T_\Omega)\lesssim\rho'\lesssim[w_m]_{A_2}$ from
\eqref{known} and apply \eqref{basic} below to the sparse sum.

To prove the displayed lower bound, fix $i\in\Gamma$. Let $P$ and $P'$ be the cubes centered
at $i$ and $i+z_0$ of side lengths $R/\sqrt d$ and $r/\sqrt d$,
respectively. They lie inside the two corresponding balls. For a
large number $B$ put
\[
 u=\min(\sigma_m,B)\ind_P+\ind_{P'},\qquad
 v=\ind_P+\min(w_m,B)\ind_{P'} .
\]
Both squared norms are at most $\sigma_m(P)+w_m(P')\lesssim m$.
Put $p_*=d/(d-1/m)$. The integral of $\sigma_m^{p_*}$ on $P$ is
infinite, as is that of $w_m^{p_*}$ on $P'$, since both powers
have a singularity of order $d$. We can therefore take $B$ so large
that
\[
 |P|\avp{u}{P}{p_*}\ge m^3,\qquad
 |P'|\avp{v}{P'}{p_*}\ge m^3 .
\]
If $p\ge p_*$ or $q\ge p_*$, a family consisting of the corresponding
single cube gives $\Lambda_{p,q}(u,v)\ge m^3$. In this case use
$C_{p,q}(T_\Omega)\gtrsim1$.

If $p,q<p_*$, then $\min(p',q')\ge dm$, so
$C_{p,q}(T_\Omega)\gtrsim m$. Now use the sparse family of concentric
cubes $P_j=2^{-j}P$, $0\le j\le m$. Indeed, the sets
$P_j\setminus P_{j+1}$ are disjoint and have measure at least
$|P_j|/2$, where $P_{m+1}=2^{-m-1}P$. By homogeneity on $P$,
\[
 \sigma_m(P_j)=2^{-j/m}\sigma_m(P)\simeq_d m .
\]
Since there are only finitely many such cubes, we may choose
$B$ large enough that $\int_{P_j} u\ge\sigma_m(P_j)/2$
for all of them. As $v=1$ on $P$, we get
\[
 \Lambda_{p,q}(u,v)\ge\sum_{j=0}^m\int_{P_j}u\gtrsim m^2.
\]
Thus in both cases the product is at least a constant times $m^3$.
This proves the assertion because $[w_m]_{A_2}\simeq m$ and the
product of the two norms is at most $C_d m$. For these functions, optimizing the sparse bound still costs an
extra factor of $[w_m]_{A_2}^{1/2}$ compared with Theorem~\ref{main}\textup{(ii)}.

\subsection*{The upper estimate for the sparse sum}
For completeness we give the estimate used in the introduction and
in the preceding argument. Let $w\in A_2$, $\sigma=w^{-1}$ and
$\rho=1+c_d/[w]_{A_2}$, with $c_d$ sufficiently small. We claim that
\begin{equation}\label{basic}
 \sup_{\Spar}\sum_{Q\in\Spar}|Q|\av{u}{Q}\avp{v}{Q}{\rho}
 \lesssim_d [w]_{A_2}\|u\|_{L^2(w)}\|v\|_{L^2(\sigma)} .
\end{equation}
The only change in the proof of \eqref{usual} concerns the average
of $v$. For a cube $I$ and $r=\rho/(3-2\rho)$, H\"older's inequality gives
\[
 \frac{\avp{v}{I}{\rho}}{w_I}
 \le
 \left(\frac{1}{w(I)}\int_I (|v|/w)^{3/2}\,dw\right)^{2/3}
 \left(\frac{\avp{w}{I}{r}}{w_I}\right)^{1/3}.
\]
Indeed, write $|v|^\rho$ as the product of
$\big((|v|/w)^{3/2}w\big)^{2\rho/3}$ and $w^{\rho/3}$ and apply
H\"older's inequality with exponents $3/(2\rho)$ and $3/(3-2\rho)$.
Since $r-1=3(\rho-1)/(3-2\rho)$, the second factor is bounded by a
dimensional constant by the reverse H\"older inequality
\cite{HPR,HRT}.

As in \eqref{usual}, cover each $Q$ by a cube $I$ of comparable
size from one of a fixed finite number of dyadic grids. For each
such grid $\D$, on the disjoint sparse subset of $Q$ the product of
the averages over $Q$ is bounded by
\[
 C_d[w]_{A_2}\,
 M^\D_\sigma(|u|/\sigma)
 \big(M^\D_w((|v|/w)^{3/2})\big)^{2/3}.
\]
Integrate over these subsets and use Cauchy--Schwarz with the
reciprocal weights $\sigma,w$. The dyadic maximal theorem in
$L^2(\sigma)$ and $L^{4/3}(w)$ gives \eqref{basic}.

\section*{Acknowledgement of AI assistance}
We made extensive use of ChatGPT (OpenAI) in the research leading
to this paper. ChatGPT proposed key ideas and developed substantial
parts of the proofs, including the argument that yields the square
root of the Dini integral in Theorem~\ref{main}\textup{(i)}.
We also used it to check and simplify the arguments and to draft
and revise the manuscript. We take full responsibility for the
contents of this paper.

\end{document}